\documentclass[12pt,reqno]{amsart}

\usepackage{amssymb,amsmath,amsthm,mathtools,wasysym,calc,verbatim,enumitem}
\usepackage{tikz,pgfplots,hyperref,url,mathrsfs,cite,bbm,bm,comment}

\usetikzlibrary{shapes.geometric}

\usepackage{fullpage}
\usepackage{comment}
\mathtoolsset{showonlyrefs}
\usepackage{scalerel}
\usepackage{stackengine}
\stackMath

\newcommand\pig[1]{\scalerel*[5pt]{#1}{%
  \ensurestackMath{\addstackgap[0.5pt]{#1}}}}
  \newcommand\pigl[1]{\hspace{0.05cm}\mathopen{\pig{#1}}\hspace{0.03cm}}

\newtheorem{theorem}{Theorem}[section]
\newtheorem{lemma}[theorem]{Lemma}

\newtheorem{observation}[theorem]{Observation}
\newtheorem{claim}[theorem]{Claim}

\newtheorem{corollary}[theorem]{Corollary}
\newtheorem{conjecture}[theorem]{Conjecture}

\theoremstyle{definition}
\newtheorem{definition}[theorem]{Definition}
\newtheorem{remark}[theorem]{Remark}

\renewcommand{\phi}{\varphi}

\newcommand{\gap}{\hspace{0.02cm}}
\newcommand{\gaap}{\hspace{0.03cm}}
\newcommand{\gaaap}{\hspace{0.04cm}}

\newcommand{\ina}{\hspace{0.015cm}\in\hspace{0.01cm}}
\newcommand{\inaa}{\hspace{0.02cm}\in\hspace{0.02cm}}
\newcommand{\inc}{\hspace{0.01cm}\in\hspace{0.03cm}}

\newcommand{\eqa}{\hspace{0.02cm}=\hspace{0.015cm}}

\newcommand{\eps}{\varepsilon}
\newcommand{\cF}{\mathcal F}
\newcommand{\cE}{\mathcal E}
\newcommand{\cG}{\mathcal G}

\newcommand{\cC}{\mathcal C}
\newcommand{\cL}{\mathcal L}

\newcommand{\cH}{\mathcal H}

\newcommand{\cT}{\mathcal T}

\newcommand{\cJ}{\mathcal J}

\def\1{\mathbbm{1}}

\renewcommand{\le}{\leqslant}
\renewcommand{\ge}{\geqslant}

\newcommand{\Ex}{\mathbb E}
\renewcommand{\Pr}{\mathbb{P}}

\newcommand{\N}{\mathbb N}

\newcommand\del{\partial}
\newcommand\cc{\mathrm{c}}
\newcommand\tv{{\tilde{v}}}
\newcommand\te{{\tilde{e}}}

\DeclarePairedDelimiter{\ceil}{\lceil}{\rceil}

\begin{document}

\title{Universality in random graphs via containers} 

\author{Marcelo Campos, Patrick Morris, Robert Morris and Oliver Riordan}

\address{IMPA, Estrada Dona Castorina 110, Jardim Bot\^anico, Rio de Janeiro, 22460-320, Brasil}\email{marcelo.campos|rob@impa.br}

\address{Departament de Matem\`atiques and IMTECH, Universitat Polit\`ecnica de Catalunya (UPC), Carrer de Jordi Girona, 31, 08034 Barcelona, Spain}\email{pmorrismaths@gmail.com}

\address{Mathematical Institute, University of Oxford, Radcliffe Observatory Quarter, Woodstock Road, Oxford, OX2 6GG, UK}\email{riordan@maths.ox.ac.uk}

\thanks{MC was partially supported by Serrapilheira (grant R-2412-51283) and by FAPERJ (Proc.~E09/2025 204.439/2025); PM by a Ram\'on y Cajal fellowship RYC2024-049272-I and grant PID2025-170344NA-I00, funded by MICIU/AEI/10.13039/501100011033; and RM by FAPERJ (Proc.~E-26/204.288/2024) and by CNPq (Proc.~303681/2020-9, Proc.~407970/2023-1 and Proc.~305818/2026-0).}

\begin{abstract}
In this paper we prove universality in $G(n,p)$ for spanning bounded-degree graphs down to the $2$-density threshold. In particular, it follows from our main result that, for every fixed $\Delta \ge 2$ and $\eps > 0$, if 
$$p \ge n^{-2/(\Delta+2)+\eps},$$
then with high probability $G(n,p)$ contains every graph with $n$ vertices and $\Delta(H) \le \Delta$. 
\end{abstract}

\maketitle

\vspace{-1em}

\section{Introduction}

One of the most basic and fundamental questions you can ask about a random graph is: which graphs is it likely to contain as a subgraph? This question is particularly challenging for spanning subgraphs, and has been a driving force in the development of the area over several decades. Famous milestones include the work of P\'osa~\cite{Posa}, who showed that $n^{-1} \log n$ is the threshold for Hamiltonicity, 
of Johansson, Kahn and Vu~\cite{JKV}, who showed that 
$$p_\Delta = n^{-2/(\Delta+1)} \pigl( \log n \pig)^{1/{\Delta + 1 \choose 2}}$$
is the threshold for a $K_{\Delta+1}$-factor, and of Montgomery~\cite{M19} on the threshold for trees. 

More recently, there have been a series of important breakthroughs~\cite{ALWZ,FKNP,PP} relating the thresholds of general monotone properties to the existence of covers, culminating in the elegant proof by Park and Pham~\cite{PP} of the Kahn--Kalai conjecture~\cite{KahnKalai}, which states that the threshold of any monotone property differs from its expectation threshold (see Section~\ref{sec:Containers}) by at most a factor of order $\log n$. The main theorems of~\cite{FKNP,PP}, combined with$\gaap$\footnote{Alternatively, one can deduce the Johansson--Kahn--Vu theorem from the main theorem of either~\cite{FKNP} or~\cite{PP} using the couplings in~\cite{H21K3s,R-copies}.} that of Johansson, Kahn and Vu~\cite{JKV}, both easily imply that for any graph $H$ with $n$ vertices and maximum degree $\Delta$, the threshold for the existence of a copy of $H$ in $G(n,p)$ is at most~$p_\Delta$. Despite this significant progress, however, another longstanding folklore conjecture in the area (stated explicitly in~\cite{FKL}) has remained wide open: that if $p \gg p_\Delta$, then with high probability $G(n,p)$ contains \emph{every} graph $H$ with $n$ vertices and maximum degree $\Delta$. 

\subsection*{Universality for bounded-degree subgraphs} \label{sec:Delta univ}

A graph $G$ is said to be \emph{universal} for a family $\cH$ of graphs if $G$ contains a copy of every $H \in \cH$. The first universality results for bounded-degree graphs in $G(n,p)$ were obtained around 25 years ago, by Alon, Capalbo, Kohayakawa, R\"odl, Ruci\'nski and Szemer\'edi~\cite{ACKRRSz}, who adapted an approach of Alon and F\"uredi~\cite{AF} for finding copies of a (single) spanning subgraph $H$ in $G(n,p)$, to show that if
$$p \gg \bigg( \frac{\log n}{n} \bigg)^{1/\Delta},$$
then with high probability $G(n,p)$ contains every graph with maximum degree $\Delta$ and at most $(1 - \eps)n$ vertices for some constant $\eps > 0$ 
(we call such graphs \emph{almost-spanning}). The method was later developed further by Dellamonica, Kohayakawa, Rödl and Ruciński~\cite{DKRR1,DKRR2}, who extended the result from~\cite{ACKRRSz} to spanning subgraphs, and by Conlon, Ferber, Nenadov and Škorić~\cite{CFNS} and Ferber and Nenadov~\cite{FN}, who improved the exponent to $\frac{1}{\Delta - 1} + o(1)$ for almost-spanning subgraphs, and to $\frac{1}{\Delta - 1/2} + o(1)$ for spanning subgraphs, respectively. 

The approach used in these papers has a natural barrier at $\tfrac{1}{\Delta-1}$, for both the spanning and the almost-spanning cases (see~\cite[Section 6]{FN}), and moving beyond this appears to require new ideas. Indeed, the only improvements over this bound in special cases have been obtained using very different approaches: the case of trees was resolved by Montgomery~\cite{M19} using a revolutionary new version of the absorption method (see also the recent improvement in~\cite{CLZ}), 
and the case $\Delta = 2$ was resolved by Ferber, Kronenberg and Luh~\cite{FKL}, by combining the technique of Montgomery~\cite{M19} with the theorem of Johansson, Kahn and Vu~\cite{JKV}. 

Our main aim in this paper is to significantly improve these results when $\Delta$ is large, obtaining an exponent within $O\pig( \Delta^{-2} \pig)$ of the conjecture 
for spanning subgraphs of $G(n,p)$. To be precise, we will prove the following theorem. 

\begin{theorem}\label{thm:maxdeg}
Let $\gap \Delta \ge 2$ and $\eps > 0$ be fixed. If $\gaap p \ge n^{-2 / (\Delta + 2) + \eps}$ then with high probability $G(n,p)$ contains every graph $H$ with $n$ vertices and $\Delta(H) \le \Delta$. 
\end{theorem}

As we mentioned above, the threshold for the existence of a $K_{\Delta+1}$-factor is $n^{-2/(\Delta + 1)+o(1)}$, which is conjectured to also be the threshold for universality. In fact, most of our proof will still work under this weaker assumption, and in Section~\ref{sec:conc} we show how a conjecture of$\gaap$\footnote{More precisely, this was originally asked as a question by Campos and Samotij~\cite{CS}, and then conjectured by Campos and Cheng~\cite{CC}.} Campos, Samotij and Cheng~\cite{CC,CS} would (together with the method of this paper) allow one to replace the exponent $\frac{2}{\Delta+2} + o(1)$ in Theorem~\ref{thm:maxdeg} by the optimal exponent $\frac{2}{\Delta+1} + o(1)$.  

\subsection*{Subgraphs with bounded degeneracy}

Another family of graphs for which the problem of universality has been extensively studied is that of $d$-degenerate graphs. Here the lower bound comes from graphs with roughly $dn$ edges, which typically fail to appear in $G(n,p)$ when $p \ll n^{-1/d}$, by a simple 1st moment argument. Matching upper bounds for graphs~of~bounded maximum degree were proved by Montgomery~\cite{M19} for trees (that is, the case~$d = 1$), by Riordan~\cite{R00} for a single $d$-degenerate graph, and by Nenadov~\cite{N16} (up to a small~polylogarithmic factor) 
for almost-spanning $d$-degenerate graphs.

For spanning universality, on the other hand, the best previous result is due to Ferber and Nenadov~\cite{FN}, who obtained an upper bound of the form $n^{-1/2d + o(1)}$. Our second result closes this gap, answering a question of Ferber and Nenadov \cite{FN}, and giving a tight bound on the threshold for spanning universality, up to a factor of $n^{o(1)}$.  

\begin{theorem}\label{thm:degen}
Let $\gap \Delta \ge d \ge 1$ and $\gap \eps > 0$ be fixed. If $\gaap p \ge n^{-1/d+\eps}$ then with high probability $G(n,p)$ contains every $d$-degenerate graph $H$ with $n$ vertices and $\Delta(H) \le \Delta$.
\end{theorem}

As noted above, Theorem~\ref{thm:degen} establishes the tight threshold up to the factor $o(1)$ in the exponent whenever $\Delta \ge 2d$ (for example, consider the power of a path). Observe also that the case $d = 1$ of Theorem~\ref{thm:degen} implies that the threshold in $G(n,p)$ for universality of bounded-degree spanning trees is $n^{-1+o(1)}$. Our method therefore provides a new (and completely different) proof of a weak version of the theorem of Montgomery~\cite{M19} for trees. 

\subsection*{Universality down to the $m_2$-density threshold}

We will next state a more general theorem that easily implies Theorems~\ref{thm:maxdeg} and~\ref{thm:degen}, and also  (sometimes sharp) bounds for several other natural families of graphs (see Section~\ref{sec:applications}). To motivate the statement, note that we obtain a lower bound on the threshold from each subgraph $F$ of a graph $H$ in our family $\cH$: by Markov's inequality, $n^{v(F)} p^{e(F)}$ must be at least the number of copies of $F$ in $H$ if the event $H \subset G(n,p)$ is to hold with high probability. It is therefore natural that the `densest' subgraph that appears in our family should control the threshold. 

To be precise, recall that the $2$-density of a graph $H$ is defined to be
$$m_2(H) = \max \bigg\{ \gaaap \frac{e(F)-1}{v(F)-2} \gaap : \gaap F \subset H, \, v(F) \ge 3 \gap \bigg\}.$$
In the context of the random graph $G(n,p)$, we will refer to the function $p = n^ {-1/m_2(H)}$ as the $2$-density threshold of $H$. Our main theorem is that $G(n,p)$ is universal for all bounded-degree spanning graphs $H$ such that $p$ is significantly above the $2$-density threshold of $H$. 

\begin{theorem}\label{thm:universality:m2H}
Let $\gap \Delta \ge \lambda \ge 1$ and $\gap \eps > 0$ be fixed. If $\gaap p \ge n^{-1/\lambda + \eps}$ then with high probability $G(n,p)$ contains every graph $H$ with $n$ vertices, $\Delta(H) \le \Delta$ and $m_2(H) \le \lambda$. 
\end{theorem}

Theorem~\ref{thm:universality:m2H} significantly improves the best-known bounds for universality in $G(n,p)$ in various settings, and sometimes\footnote{In general, observe that if there exists $F \subset H \in \cH$ with $(e(F) - 1)/(v(F)-2) \ge \lambda - \eps$ and $v(F) \to \infty$, then the threshold for being universal for $\cH$ is at least $n^{-1/\lambda - \eps}$. Thus the bound given by Theorem~\ref{thm:universality:m2H} for a family $\cH$ is best possible up to a factor of $n^{o(1)}$ unless the densest subgraphs in $\cH$ are all of bounded size.}  even provides sharp bounds (as in Theorem \ref{thm:degen}). Nevertheless, we will argue in Section~\ref{sec:conc} that the `correct' measure should really be the $1$-density. Indeed, all of the new ideas in this paper will work for graphs $H$ with $m_1(H) \le \lambda$, and it is only our main tool, a consequence of a recent container theorem of Campos and Cheng~\cite{CC}, which requires the stronger condition $m_2(H) \le \lambda$ as in the theorem (see Section~\ref{sec:CSC}). 

In Section~\ref{sec:outline}, we will begin by stating the result of Campos and Cheng~\cite{CC}, which bounds the probability that a $p$-random subset of the vertex set of a hypergraph with no low-weight cover is independent. This bound generalises the Park--Pham theorem, and provides a strong enough bound to allow a union bound over graphs $H$ in our family. It was deduced in~\cite{CC} from a container theorem with logarithmic dependence on the uniformity, which they proved using a container theorem of Campos and Samotij~\cite{CS} that has no dependence at all on the uniformity, but also an unusual conclusion that is not easy to work with. 

Our main task will therefore be to show that a certain hypergraph has no low-weight cover. More precisely, we will first sprinkle a graph $G_1 \sim G(n,p)$, which we use to deal with `local obstructions' (such as isolated vertices), and then apply the Campos--Cheng theorem to the hypergraph of fragments of copies of $H$ with respect to $G_1$. We will thus obtain a bound on the probability that the edge set of $G_2 \sim G(n,p)$ is an independent set in the set of fragments, which is the same thing as the graph $G_1 \cup G_2$ being $H$-free.  

To show that the hypergraph of fragments has no low-weight cover, our two main probabilistic tools will be the Lu--Sz\'ekely Local Lemma~\cite{LSz} and Janson's inequality~\cite{Janson}, which we will use in a non-standard form due to Campos and Samotij~\cite{CS}. The idea is to let $\cC$ be an arbitrary low-weight hypergraph, and use the Lu--Sz\'ekely Local Lemma to find a copy of $H$ that is not covered by $\cC$. To do so, we will first need to cover the high-degree vertices of $\cC$, which we do using Janson's inequality. In Section~\ref{sec:outline} we will describe this strategy in more detail, state our two key lemmas, which deal with the pre-embedding step and the application of the local lemma respectively, and show how these lemmas imply our main theorems. 
The two lemmas are proved in Sections~\ref{sec:pre} and~\ref{sec:local}. Finally, in Section~\ref{sec:conc} we will state a conjecture that strengthens Theorem~\ref{thm:universality:m2H} and show that it follows from a conjecture of Campos, Samotij and Cheng~\cite{CC,CS}, give a few more applications of Theorem~\ref{thm:universality:m2H}, and note how the proof can be simplified for almost-spanning subgraphs. 

\subsection*{AI declaration:} All of the ideas in this paper were developed by the authors without any use of AI tools, almost entirely during visits of the second and fourth authors to IMPA in November 2024, April 2025 and April 2026. The missing piece of the puzzle, Theorem~\ref{thm:CC}, was proved recently by Campos and Cheng,  who were partly inspired by a lemma suggested by AI (see the discussion in~\cite{CC} for more details). The paper was also written entirely by the authors, without any use of AI tools.

\section{An outline of the proof}\label{sec:outline}

In this section we will state the main tools that we will use in the proof, and the two key lemmas of this paper, which we will prove in Sections~\ref{sec:pre} and~\ref{sec:local}. We will also show how to deduce our main theorems from these lemmas. We begin by introducing our most important tool, which was proved recently by Campos and Cheng~\cite{CC} via a new container theorem, which they deduced from a container theorem of Campos and Samotij~\cite{CC}.

\subsection{Containers meets Park--Pham} \label{sec:Containers}

A \emph{cover} $\cC$ of a hypergraph $\cF$ is a hypergraph on the same vertex set such that every hyperedge $E \in \cF$ contains a (non-empty) hyperedge $C \in \cC$. For $q > 0$, the \emph{$q$-weight} of $\cC$ is
\begin{equation}\label{def:wq}
 w_q(\cC) = \sum_{C \inc \cC} q^{|C|}.
\end{equation}
The Park--Pham theorem~\cite{PP} says that if $w_q(\cC) \ge 1$ for every cover $\cC$ of $\cF$, then 
$$\Pr\big( e\pig( \cF[V_p] \pig) = 0 \big) \to 0$$
for every $p \gg q \log v(\cF)$. Here we write $\cF[W]$ for the sub-hypergraph of $\cF$ induced by the vertices of $W$, so $e\pig( \cF[W] \pig) = 0$ if and only if $W$ is an independent set in $\cF$, and $V_p$ for the random subset of $V$ obtained by selecting each element independently with probability $p$.

We will use the following result of Campos and Cheng~\cite{CC}, which requires a stronger lower bound on the $q$-weight of a cover, but in return provides a much stronger probability bound. In particular, this probability bound will allow us to take a union bound over graphs $H$. 

\begin{theorem}[Campos and Cheng]\label{thm:CC}
Let $N \in \N$, $0 < q < \delta < 1/2$ and 
\begin{equation}\label{CCcond}
 p \ge \frac{2^{12}\log (1/\delta)}{\delta} \pigl( \log N \hspace{0.01cm} \pig)^2 \gap q.
\end{equation}
If $\gaap \cF$ is an $N$-vertex hypergraph such that $w_q(\cC) \ge 4\delta qN$ for every cover $\cC$ of $\cF$, then 
$$\Pr\big( e\pig( \cF[V_p] \pig) = 0 \big) \le e^{-\delta pN}.$$
\end{theorem}

In order to understand how we apply Theorem~\ref{thm:CC}, let us first consider the simpler setting of almost-spanning graphs. In this case it turns out that if $m_2(H) \le \lambda$ and $q = n^{-1/\lambda + \eps}$, then every cover $\cC$ of the $e(H)$-uniform hypergraph $\cF_H$ that encodes the (edge-sets of) copies of $H$ in $E(K_n)$ has $q$-weight $w_q(\cC) = \Omega(qn^2)$, and therefore if $p \ge n^\eps q = n^{-1/\lambda + 2\eps}$, then the probability that $G(n,p)$ is $H$-free is at most $\exp\pig( - cpn^2 \pig)$ for some constant $c > 0$, which is more than sufficient for a union bound over the $n^{O(n)}$ choices for $H$ with $\Delta(H) \le \Delta$. 

To show that $\cF_H$ has no cheap cover, the idea is to consider an arbitrary hypergraph $\cC$ with vertex set $E(K_n)$ and $w_q(\cC) = o(qn^2)$, and find a copy of $H$ in $K_n$ that does not contain any $C \in \cC$ as a subgraph. To do so, we choose a random injection $f \gaap \colon V(H) \to V(K_n)$, and use the Lu--Sz\'ekely Local Lemma~\cite{LSz} (see Section~\ref{sec:LSzLL}, below) to show that the image $f(H)$ avoids $\cC$ with positive probability. This follows from the method of Section~\ref{sec:local}, though for almost-spanning $H$ the details are quite a bit simpler, since we can easily avoid using high-degree vertices of $\cC$ when choosing the injection $f$ (see Section~\ref{sec:almost}).

For spanning graphs $H$, on the other hand, the situation is unfortunately significantly more complicated. One simple reason for this$\gaap$\footnote{There are also many other more complicated `local obstructions' to universality, but for the sake of illustration and motivation, in this general discussion we will focus on this very simple one.} is that for any $H\in \cH$ with no isolated vertices, there is a cover $\cC$ formed by $n-1$ singleton elements, corresponding to the $n-1$ edges incident with a given vertex $v$ of $K_n$. This cover has weight $(n-1)q$, which is too small. This is not a weakness in Theorem~\ref{thm:CC}; indeed, one way for $G(n,p)$ to fail to contain a copy of $H$ is for $v$ to be isolated in $G(n,p)$, which has probability $(1-p)^{n-1}\approx e^{-pn}$, which is much larger than $n^{-Cn}$. The reason why this doesn't doom our union bound approach is that it is the \emph{same} `local' obstruction causing a problem for every $H\in \cH$, suggesting that we somehow need to treat such local obstructions outside the union bound. 

Motivated by this, we will consider a two-round exposure, working (for notational convenience) in $G(n,2p)$ rather than $G(n,p)$, and writing this graph as (essentially) the union of two independent random graphs $G_1$ and $G_2$, where $G_i \sim G(n,p)$. We first expose $G_1$, showing that with high probability it has certain pseudorandom properties which prevent local obstructions from causing problems (in particular, it has minimum degree close to $pn$). The failure probability here only needs to be $o(1)$. Then we consider a particular $H\in \cH$, and use Theorem~\ref{thm:CC} to show that with very high probability (failure probability smaller than $n^{-Cn}$) the graph $G_2$ has the property that its union with $G_1$ contains a copy of $H$.

To be a little more precise, the aim in the second part of the argument is to show that for a given $H\in \cH$, with very high probability $G_2$ contains the edges in $E(H') \setminus E(G_1)$ for some copy $H'$ of $H$ with vertex set $V(G_1) = V(G_2)$. In order to apply Theorem~\ref{thm:CC}, we need to show that the hypergraph formed by this collection of `fragments' of $H$ has no cheap cover. To do this, we will let $\cC$ be a hypergraph with vertex set $E(K_n)$ and $w_q(\cC) = o(qn^2)$, and use the Lu--Sz\'ekely Local Lemma to find a copy $H'$ of $H$ in $K_n$ such that the fragment $E(H') \setminus E(G_1)$ does not contain any edge of the hypergraph $\cC$.

One problem that arises when trying to find a copy of $H$ that avoids $\cC$ is that some vertices might be involved in many elements of $\cC$. More precisely, we say that a vertex $v$ is `bad' if the total weight of those $C \in \cC$ such that $v$ is contained in an edge of $C$ is at least $\Omega(qn)$. (For example, $v$ would be bad if $\cC$ contained all of the edges incident to it as singletons.) By double counting, there can only be $o(n)$ such `bad' vertices, so for almost-spanning $H$ we can just avoid choosing these vertices in our random embedding. For spanning $H$, on the other hand, we deal with this problem by using the graph $G_1$ to cover the set of bad vertices with suitable parts of $H$, and then consider a random embedding of the rest of $H$. 

Our two key lemmas (stated in Section~\ref{sec:key:lemmas}, below) will therefore be roughly as follows. Lemma~\ref{preembed} says$\gaap$\footnote{The actual statement is more complicated, since we will also have to be able to `avoid' a certain set $Y$ of pairs of vertices, in a certain precise sense, see Definitions~\ref{def:envelops:and:avoids} and~\ref{def:G:embedding}.} that, with high probability, for every set $X$ of $o(n)$ bad vertices of $G(n,p)$, there exists a `suitable' set $W \subset V(H)$ and an embedding of $H[W]$ in $G(n,p)$ that covers $X$ (and also the neighbours of $X$). Lemma~\ref{cover}, which is deterministic, then says that if $G_1$ has this property, then every cover $\cC$ of the fragments $E(H') \setminus E(G_1)$ has small $q$-weight. 

In the next two subsections we will state two probabilistic lemmas that we will need in order to prove our two key lemmas. First, in Section~\ref{sec:LSzLL}, we will recall from~\cite{LSz} the statement of the Lu--Sz\'ekely Local Lemma, which will be our main tool in the proof of Lemma~\ref{cover}. Then, in Section~\ref{sec:Janson}, we will state a variant of Janson's inequality, which was proved in~\cite{CS}, and which we will use to prove Lemma~\ref{preembed}.

\subsection{The Lu--Sz\'ekely Local Lemma}\label{sec:LSzLL}

Our second main tool is a variant of the Lov\'asz Local Lemma~\cite{LLL}, proved about 20 years ago by Lu and Sz\'ekely~\cite{LSz}, which provides a similar conclusion to the original Local Lemma in the setting of random injections. 

To state their theorem, let $U$ and $V$ be finite sets with $|U| \le |V|$, and consider the probability space given by a uniformly random injection $f \colon U \to V$. To define the bad events, fix subsets $U_1,\ldots,U_k \subset U$ and an injection $g_i \colon U_i \to V$ for each $i \in [k]$, and define  
$$A_i = \big\{ f|_{U_i} = g_i \big\}$$ 
to be the event that $f$ agrees with $g_i$ on $U_i$. 

Next, let us say that the event $A_i$ and $A_j$ \emph{conflict} if either
\begin{itemize}
\item[$(a)$] $g_i(x) \ne g_j(x)$ for some $x \in U_i \cap U_j$, or\smallskip
\item[$(b)$] $g_i(x) = g_j(y)$ for some $x \in U_i$ and $y \in U_j$ with $x \ne y$.
\end{itemize}
In other words, $A_i$ and $A_j$ conflict if they involve mapping the same element of $U$ to different places, or involve mapping different elements of $U$ to the same place. 

Lu and Sz\'ekely~\cite[Theorem~1]{LSz} proved that the graph $\Gamma$ on vertex set $\{ A_1,\ldots,A_k \}$ with an edge between conflicting events is a negative dependency graph. By (the asymmetric form of) the Lopsided Lov\'asz Local Lemma of Erd\H os and Spencer~\cite{ESLL} (see also~\cite[Lemma~3]{LSz}), this immediately implies the following theorem.

\begin{lemma}[Lu and Sz\'ekely]\label{LSzLL}
If there exist $0 \le x_1,\ldots,x_k < 1$ such that
\begin{equation}\label{eq:LSz:condition}
\Pr(A_i) \le x_i \prod_{ij \ina E(\Gamma)} \pig( 1 - x_j \pig)
\end{equation}
for each $i \in [k]$, then
$$\Pr\bigg( \bigcap_{i \eqa 1}^k A_i^\cc \bigg) \ge \prod_{i \eqa 1}^k \pig( 1 - x_i \pig) > 0.$$
\end{lemma}
 
Let us note here that in our application it will be convenient to use a slightly weaker notion of conflicting events: we will say that the events $A_i$ and $A_j$ conflict if $i \ne j$ and 
\begin{equation}\label{conflict2}
 \big( U_i \cap U_j \big) \cup \big( g_i(U_i) \cap g_j(U_j) \big) \ne \emptyset.
\end{equation}
That is, $A_i$ and $A_j$ conflict if they involve a common element of $U$ or a common element of $V$ (or both). Note that the graph of conflicting events contains $\Gamma$, and therefore the lemma trivially also applies with this broader definition of conflicting.

\subsection{A variant of Janson's inequality}\label{sec:Janson}

Our third probabilistic tool is the following variant of Janson's inequality, due to Campos and Samotij~\cite[Proposition 1.1]{CS}. 

\begin{lemma}[Campos and Samotij]\label{lem:Janson}
Let $\gap\cJ$ be an $r$-uniform hypergraph with vertex set $V$, and let $0 < p < 1/(4r)$. 
If $\gaap w_{p/(4r^2)}(\cF) \ge 8\lambda$ for every cover $\gap \cF$ of $\gap \cJ$, then
$$\Pr\big( e\pig( \cJ\pig[ V_p \pig] \pig) = 0 \big) \le e^{-\lambda}.$$
\end{lemma}

Campos and Samotij deduced Lemma~\ref{lem:Janson} from the usual form of Janson's inequality using the LYMB inequality. We will use Lemma~\ref{lem:Janson} in Section~\ref{sec:Janson:applications} to prove two lemmas about finding bounded-size subgraphs in $G(n,p)$ that avoid certain sets of vertices and pairs of vertices (see Lemmas~\ref{lem:emb1} and~\ref{step}). We remark that we could also have used the standard Janson inequalities, but Lemma~\ref{lem:Janson} simplifies the presentation.

\subsection{The key lemmas}\label{sec:key:lemmas}

We are now ready to state the two new lemmas that we will prove in Sections~\ref{sec:pre} and~\ref{sec:local}. Let us fix constants $\Delta \ge 2$ and $\eps > 0$, and functions $p = p(n)$ and $m = m(n)$, with $n \le m = o(n^2)$, and assume throughout that $n \in \N$ is sufficiently large. We~can now define the family of graphs $\cH$ that we will consider.

\begin{definition}\label{def:cH}
Let $\cH$ be the family of graphs $H$ with $n$ vertices, $\Delta(H) \le \Delta$, and 
\begin{equation}\label{eq:pq}
n^{v(F)} p^{e(F)} \ge \omega^{8e(F)} m 
\end{equation}
for every subgraph $F \subset H$ with $e(F) \ge 1$, where $\omega = n^\eps$. 
\end{definition}

We will show, for some $m \approx pn^2$, that with high probability $G(n,p)$ is universal for $\cH$. We write $m$ in~\eqref{eq:pq} instead of $pn^2$ because our two key lemmas will hold under the weaker assumption that $m \ge n$ (we need to take $m \approx pn^2$ in order to apply Theorem~\ref{thm:CC}), and $\omega$ instead of $n^\eps$ to highlight the fact that for much of the proof we will only require $\omega \to \infty$. 


In order to state our two key lemmas, we will need a few additional definitions. First, we need the important notion of easy and hard extensions of a set of vertices in a graph $H$. 

\begin{definition}\label{def:extensions}
Given a graph $H \in \cH$ and a set of `roots' $R \subset V(H)$, a graph $F \subset H$ is an \emph{extension} of $R$ in $H$ if $R \subsetneq V(F)$ and every component of $F$ contains a vertex of~$R$. 

We say that the extension $F$ of $R$ is \emph{easy} if 
\begin{equation}\label{def:extgood}
 n^{\tv(F)} p^{\te(F)} \ge \omega^{7\te(F)},
\end{equation}
where $\tv(F) = v(F) - |R|$ and $\te(F) = e(F) - e(F[R])$ denote the number of non-root vertices and edges, respectively. If an extension is not easy, then we will say that it is \emph{hard}. 
\end{definition}

Note that `easy' extensions should be easy to find, since the expected number of them in $G(n,p)$ is large. For the next three definitions, let us fix a graph $H \in \cH$ and constants
\begin{equation}\label{def:constants}
K = \bigg( \frac{3\Delta}{\eps} \bigg)^{\ceil{3/\eps}} \qquad \text{and} \qquad D = \frac{4K}{\eps}.
\end{equation}
We first define what it means for a subset of $V(H)$ to be suitable. 

\begin{definition}\label{def:good:set}
A set $W \subset V(H)$ is \emph{suitable} if there is a partition $W = W_1 \cup \cdots \cup W_\ell$ with 
\begin{itemize}
\item[$(i)$] $|W_i| \le K$ for each $1 \le i \le \ell$,\smallskip 
\item[$(ii)$] $d_H(W_i,W_j) \ge D$ for each $1 \le i < j \le \ell$, and\smallskip 
\item[$(iii)$] $W_i$ has no hard extensions in $H$ for each $1 \le i \le \ell$.
\end{itemize}
We will also say that a partition of $W$ satisfying $(i)$--$(iii)$ is a \emph{suitable partition} of $W$.  
\end{definition} 

In Section~\ref{sec:prepro} we will show that every $H \in \cH$ contains a suitable set of size $\Omega(n)$. We will embed this set in $G(n,p)$ in such a way that we `envelop' and `avoid' certain sets of `bad' vertices and pairs. To define what this means, let us first define the \emph{interior} $W_\bullet$ and \emph{vertex-boundary} $\del W$ of a set $W \subset V(H)$ as follows:
$$W_\bullet = \big\{ w \in W : N_H(w) \subset W \big\} \qquad \text{and} \qquad \del W = W \setminus W_\bullet.$$

\begin{definition}\label{def:envelops:and:avoids}
Given a suitable set $W$ with partition $W = W_1 \cup \cdots \cup W_\ell$, we say that an injection $\phi \gaap\colon W \to V(G)$ \emph{envelops} the set $X \subset V(G)$ and \emph{avoids} the set $Y \subset E(K_n)$ if
$$X \subset \phi\pig( W_\bullet \pig) \qquad \text{and} \qquad \big\{ \phi(v), \phi(w) \big\} \not\in Y$$
for every $v,w \in \del W_i$ and every $i \in [\ell]$.
\end{definition}

We are now ready to define the key property of our random graph $G \sim G(n,p)$. 

\begin{definition}\label{def:G:embedding}
A graph $G$ is \emph{$(s,t)$-good for embedding} $H$ if for any sets $X \subset V(G)$ and $Y \subset E(K_n)$ with $|X| \le s$ and $|Y| \le t$, there is a suitable set $W \subset V(H)$ with $|W| \le K |X|$ and an injection $\phi \gap \colon W \to V(G)$ with $\phi(H[W]) \subset G$ that envelops $X$ and avoids $Y$.
\end{definition}

We are now ready to state our two key lemmas, which are both stated in terms of a parameter $\delta = \delta(n)$, which is an arbitrary function satisfying $\delta \to 0$ as $n \to \infty$.

\begin{lemma}\label{preembed}
With high probability, $G(n,p)$ is $(\delta n,m)$-good for embedding every $H \in \cH$. 
\end{lemma}

We will prove Lemma~\ref{preembed} in Section~\ref{sec:pre}, using Lemma~\ref{lem:Janson}. To state our second key lemma, for each pair of graphs $G$ and $H$ with the same number of vertices, define
$$\cF_H(G) = \big\{ E(H') \setminus E(G) : H' \cong H \big\},$$
where $H'$ runs over all copies of $H$ with vertex set $V(G)$.

\begin{lemma}\label{cover}
If a graph $G$ with $n$ vertices is $(\delta n,m)$-good for embedding $H \in \cH$, then 
$$w_q(\cC) \ge \delta m$$
for every cover $\gap \cC$ of $\cF_H(G)$, where $q = \omega^{-6} p$.
\end{lemma}

We will prove Lemma~\ref{cover} in Section~\ref{sec:local}, using the Lu--Sz\'ekely Local Lemma. 

\subsection{Proof of Theorem~\ref{thm:universality:m2H}}\label{final:proof:sec}

Before turning to the (somewhat lengthy) proofs of our two key lemmas, let us note that, together with Theorem~\ref{thm:CC}, they easily imply Theorem~\ref{thm:universality:m2H}.

\begin{proof}[Proof of Theorem~\ref{thm:universality:m2H}]
Fix $\Delta \ge \lambda \ge 1$, and let $p \ge \omega^8 n^{-1/\lambda}$ and $m = \omega^{-8} pn^2$. Observe first that every graph $H$ with $n$ vertices, $\Delta(H) \le \Delta$ and $m_2(H) \le \lambda$ is contained in the family $\cH$. Indeed, by the definition of $m_2(H)$, if $p_0 = n^{-1/\lambda}$ then 
$$n^{v(F)} p_0^{e(F)} \ge p_0 n^2$$
for every subgraph $F \subset H$ with $e(F) \ge 1$, and therefore 
$$n^{v(F)} p^{e(F)} \ge \omega^{8e(F)} m$$
as claimed. It will therefore suffice to prove that the random graph $G(n,2p)$ is universal for the family $\cH$ with high probability. 

To show this, observe first that, by Lemmas~\ref{preembed} and~\ref{cover}, if $G_1 \sim G(n,p)$ and $q = \omega^{-6} p$, and setting $\delta = \omega^{-1}$ and $\delta' = \omega^{-4}$, with high probability we have
$$w_q(\cC) \ge \delta m \ge 4\delta' q N$$ 
for every $H \in \cH$ and every cover $\gap \cC$ of $\cF_H(G_1)$, where $N = {n \choose 2}$. Now, noting that
$$p = \omega^6 q \ge \frac{2^{12}\log (1/\delta')}{\delta'} \pigl( \log N \gap\pig)^2 \gap q,$$
it follows by Theorem~\ref{thm:CC} that if $G_2 \sim G(n,p)$, then
$$\Pr\big( H \not\subset G_1 \cup G_2 \big) \le e^{-\delta' pN},$$
since if $G_1 \cup G_2$ is $H$-free, then $E(G_2)$ is an independent set in $\cF_H(G_1)$. Finally, since every $H \in \cH$ has at most $\Delta n/2$ edges, there are at most $n^{O(n)}$ different graphs $H \in \cH$, and therefore the theorem follows by taking a union bound over $H \in \cH$.
\end{proof} 

Theorems~\ref{thm:maxdeg} and~\ref{thm:degen} follow easily from Theorem~\ref{thm:universality:m2H}. 

\begin{proof}[Proof of Theorem~\ref{thm:maxdeg}]
Note first that if $3 \le v(F) \le \Delta$, then 
\begin{equation}\label{eq:m2:small}
\frac{e(F) - 1}{v(F) - 2} \le \frac{{v(F) \choose 2} - 1}{v(F) - 2} = \frac{v(F) + 1}{2} \le \frac{\Delta + 1}{2}.
\end{equation}
Now observe that if $\Delta(H) \le \Delta$, then $e(F) \le \pig( \Delta / 2 \pig) \gap v(F)$ for every subgraph $F \subset H$, and if $v(F) \ge \Delta + 1$ it follows that
\begin{equation}\label{eq:m2:big}
\frac{e(F) - 1}{v(F) - 2} \le \frac{\Delta v(F) - 2}{2 v(F) - 4} = \frac{\Delta}{2} + \frac{\Delta - 1}{v(F) - 2} \le \frac{\Delta + 2}{2}.
\end{equation}
Combining these two inequalities, it follows that $m_2(H) \le (\Delta + 2) / 2$ for every graph with maximum degree $\Delta$, so the claim follows from Theorem~\ref{thm:universality:m2H}.
\end{proof}

\begin{proof}[Proof of Theorem~\ref{thm:degen}]
Note first that if $3 \le v(F) \le d$, then 
$$\frac{e(F) - 1}{v(F) - 2} \le \frac{{v(F) \choose 2} - 1}{v(F) - 2} = \frac{v(F) + 1}{2} \le \frac{d + 1}{2} \le d.$$
On the other hand, if $F$ is $d$-degenerate and $v(F) \ge d + 1$, then
$$\frac{e(F)-1}{v(F)-2} \le \frac{dv(F)-\binom{d+1}{2}-1}{v(F)-2} \le d,$$ 
since $\binom{d+1}{2} + 1 \ge 2d$ for all $d \ge 1$. Thus $m_2(H) \le d$ for every $d$-degenerate graph, so the claim again follows from Theorem~\ref{thm:universality:m2H}.
\end{proof}

\section{The pre-embedding}\label{sec:pre}

In this section we will prove Lemma~\ref{preembed}, which we restate here for convenience. Recall that $n \le m = o(n^2)$ and $\delta = \delta(n) \to 0$ (arbitrarily slowly), and from Definition~\ref{def:cH} that we write $\cH$ for the family of graphs $H$ with $n$ vertices, maximum degree at most $\Delta$, and 
\begin{equation}\label{eq:pq2}
n^{v(F)} p^{e(F)} \ge \omega^{8e(F)} m 
\end{equation}
for every subgraph $F \subset H$ with $e(F) \ge 1$, where $\omega = n^\eps$. 

\begin{lemma}\label{preembed:again}
With high probability, $G \sim G(n,p)$ has the following property. For all sets $X \subset V(G)$ and $\gaaap Y \subset E(K_n)$ with $\gap |X| \le \delta n$ and $\gaaap |Y| \le m$, and for every $\gap H \in \cH$, there exists a suitable set $\gap W \subset V(H)$ with $\gap |W| \le K |X|$, and an injection $\gap \phi \gaap\colon W \to V(G)$ with 
$$\phi(H[W]) \subset G, \qquad X \subset \phi\pig( W_\bullet \pig) \qquad \text{and} \qquad \big\{ \phi(v), \phi(w) \big\} \not\in Y$$
for every $\gap v,w \in \del W_i$ and $\gaap i \in [\ell]$, where $W = W_1 \cup \cdots \cup W_\ell$ is a suitable partition of $\gaap W$. 
\end{lemma}

It follows from Definitions~\ref{def:envelops:and:avoids} and~\ref{def:G:embedding} that this is exactly the statement of Lemma~\ref{preembed}. We will begin by showing that every $H \in \cH$ contains a large suitable set $W$. 


\subsection{Finding a suitable set in $H$}\label{sec:prepro}

In this subsection we will find $\Omega(n)$ bounded-size well-separated sets in each $H \in \cH$ that moreover have no hard extensions in $H$. In order to construct the embedding $\phi$ of $H[W]$ into $G$, we will need these subgraphs to have some additional structure, which is given by the following definition. 

\begin{definition}\label{def:gadgets}
A \emph{$t$-gadget} $J \gap$ for a graph $H$ is a connected induced subgraph of $H$ with the following properties:~$J$ has at most $\pig( 3\Delta/\eps \pig)^t$ vertices, and there exists a nested sequence 
$$\{v\} = T_0 \subset T_1 \subset \cdots \subset T_t = V(J)$$ 
of subsets of $V(J)$ such that 
$$N_H\pig( T_{i-1} \pig) \subset T_i \qquad \text{and} \qquad T_i \gap\text{ has no hard extensions in } H$$
for each $1 \le i \le t$. We call $v$ the \emph{root} of $J$, and $T_t \setminus T_{t-1}$ the \emph{fringe} of $J$.
\end{definition}

The main result of this subsection is that each $H \in \cH$ contains many $t$-gadgets. 

\begin{lemma}\label{lem:many:gadgets}
Let $\gap t \in \N$ be fixed. If $\gaap n$ is sufficiently large, then for each $H \in \cH$, there exists a $t$-gadget $J$ for $H$ such that $H$ contains $\delta n$ copies of $J$, at pairwise distance at least $D$.
\end{lemma}

We will build our gadgets step by step; in each step we will apply the following lemma. 


\begin{lemma}\label{closure}
For any $H \in \cH$ and $S \subset V(H)$ such that $H[S]$ is connected, there exists a set $S \subset T \subset V(H)$ with $|T| \le \pig( 2 / \eps \pig) |S|$ such that $H[T]$ is connected and $T$ has no hard extensions in $H$.
\end{lemma}

\begin{proof}  
Set $S_0 = S$, and repeatedly replace $S_i$ by the vertex set $S_{i+1}$ of a hard extension of $S_i$ in $H$, until we reach a set $T = S_k$ with no hard extensions in $H$. We claim that this process terminates, and that $e\pig( H[T] \pig) - e\pig( H[S] \pig) \le |S|/\eps$. To show this, let us define
$$h(F) = n^{v(F)} p^{e(F)} \omega^{-8e(F)}$$
for each subgraph $F \subset H$, and observe that if $e(F) \ge 1$ then $h(F) \ge m$, by~\eqref{eq:pq}. Now, set $F_i = H[S_i]$ for each $i \ge 0$, and recall from~\eqref{def:extgood} that, since $F_i$ is a hard extension of $S_{i-1}$, 
$$ n^{\tv(F_i)} p^{\te(F_i)} < \omega^{7\te(F_i)}$$
for each $i \ge 1$, where $\tv(F_i) = |S_i| - |S_{i-1}|$ and $\te(F_i) = e(F_i) - e(F_{i-1}) > 0$ are the number of non-root vertices and edges of $F_i$, respectively. It follows that
\begin{equation}\label{eq:hFi:ratio}
\frac{h(F_i)}{h(F_{i-1})} = n^{\tv(F_i)} p^{\te(F_i)} \omega^{-8\te(F_i)} \le \omega^{-\te(F_i)} \le n^{-\eps}
\end{equation}
for each $i \ge 1$. Since $h(F_0) \le n^{|S|}$ and $h(F_i) \ge 1$ for every $i \ge 0$, it follows that the process ends after at most $|S| / \eps$ steps, so $T = S_k$ for some $k \ge 0$, and moreover
$$e(F_k) - e(F_0) = \sum_{i \eqa 1}^k \te(F_i) \le \frac{|S|}{\eps},$$
as claimed. Finally, since $H[S]$ is connected, and recalling from Definition~\ref{def:extensions} that each component of $F_i$ contains a vertex of $S_{i-1}$ (since $F_i$ is an extension of $S_{i-1}$) it follows (by induction on $i$) that each graph $F_i$ is connected, and also that
$$v(F_k) - v(F_0) \le e(F_k) - e(F_0) \le \frac{|S|}{\eps}.$$
Thus $|T| \le |S| + |S|/ \eps \le \pig( 2 / \eps \pig) |S|$, as claimed. 
\end{proof}

Applying Lemma~\ref{closure} repeatedly, we obtain a $t$-gadget. 

\begin{lemma}\label{gadgets}
Let $\gap t \in \N$ be fixed. If $\gaap n$ is sufficiently large, then for each $H \in \cH$ and each $v \in V(H)$, there exists a $t$-gadget for $H$ with root $v$.
\end{lemma}

\begin{proof}
Set $T_0 = \{v\}$, and for each $0 \le i \le t - 1$, define $T_{i+1}$ as follows:~set $S_i = N_H\pig( T_i \pig)$, and let $T_{i+1}$ be the set obtained by applying Lemma~\ref{closure} to $S_i$. Since 
$$|S_i| \le (\Delta+1) |T_i| \qquad \text{and} \qquad |T_{i+1}| \le \frac{2|S_i|}{\eps}$$ 
for each $0 \le i \le t - 1$, it follows that the graph $J = H[T_t]$ has at most $\pig( 3\Delta / \eps \pig)^t$ vertices. The graphs $H[S_i]$ and $H[T_i]$ are also all connected, by induction on $i$, and the sequence
$$\{v\} = T_0 \subset T_1\subset \cdots \subset T_t = V(J),$$ 
satisfies
$$N_H\pig( T_{i-1} \pig) \subset T_i \qquad \text{and} \qquad T_i \gap\text{ has no hard extensions in } H$$
for each $1 \le i \le t$, as required.
\end{proof}

Lemma~\ref{lem:many:gadgets} now follows easily.

\begin{proof}[Proof of Lemma~\ref{lem:many:gadgets}]
Since each $t$-gadget has at most $K$ vertices, there are at most $2^{K^2}$ different (labelled) $t$-gadgets, up to isomorphism. Since, by Lemma~\ref{gadgets}, every vertex of $H$ is the root of some $t$-gadget, it follows that there is a $t$-gadget $J$ such that $2^{-K^2} n$ vertices of $H$ can serve as the root of $J$. Since $H$ has maximum degree at most $\Delta$, and each $t$-gadget is connected, each of these copies of $J$ is within distance $D$ of at most $\Delta^{D+2K}$ other copies (since their roots are within distance $D + 2K$ of each other). We can therefore (greedily) find a subset of $\Delta^{-(D+2K)} 2^{-K^2} n \ge \delta n$ copies at pairwise distance at least $D$, as claimed. 
\end{proof}


\subsection{Embedding gadgets in $G(n,p)$}

We will next state our main lemma about embedding $t$-gadgets in $G(n,p)$. Let us say that $J$ is a $t$-gadget if it is a $t$-gadget for $H$ for some $H \in \cH$. Let us also fix $s = \ceil{1/\eps}$ and $t = \ceil{3/\eps}$ and a partition $V(G) = V_1 \cup \cdots \cup V_s$ into sets of size $n/s$ (this partition will play an important role in Section~\ref{sec:preembed:final}).

\begin{lemma}\label{embmain} 
With high probability, $G \sim G(n,p)$ has the following property for each $j \in [s]$. For every $\gap t$-gadget $J$ and all sets $\gaap U,S,X \subset V(G)$ and $\gaap Y \subset E(K_n)$ with 
\begin{equation}\label{eq:embmain}
|S| \le \omega^2 \gap |U|, \qquad |S| + |X| \le \frac{n}{4s} \qquad \text{and} \qquad |Y| \le m,
\end{equation}
there exists a copy of $\gap J$ in $\gap G$, rooted at a vertex in $\gap U$, with all other vertices in $\gap V_j \setminus S$, and whose fringe (outer layer) contains no element of $\gaap X$ or $\gaaap Y$.
\end{lemma}

In words, this says that, if $U$ is not too much smaller than $S$, then we can cover some vertex $u \in U$ with a copy of $J$ rooted at $u$, whose remaining vertices are in $V_j \setminus S$, and whose fringe avoids the sets $X$ and $Y$. We will apply this property iteratively in order to envelop the bad vertices, using the set $S$ and the partition $V(G) = V_1 \cup \cdots \cup V_s$ to ensure that the copies of $J$ are vertex-disjoint (see Section~\ref{sec:preembed:final}).  

The proof of Lemma~\ref{embmain} heavily uses the structure of $t$-gadgets. First, for each $i \in [t-1]$ in turn, we will use Janson's inequality (in the form of Lemma~\ref{lem:Janson}) to build a large family of `well-distributed' copies of the $i$-gadget $J_i = J[T_i]$. One final application of Janson's inequality will then give us a copy of $J$ whose fringe avoids $X$ and $Y$. 

More precisely, in the next subsection we will use Lemma~\ref{lem:Janson} to prove two probabilistic lemmas, which are the only properties of $G(n,p)$ that we will need in the proof of Lemma~\ref{preembed:again}. The first is a simplified version of Lemma~\ref{embmain} without the sets $X$ and $Y$ (see Lemma~\ref{lem:emb1}), and follows easily from Lemma~\ref{lem:Janson}, together with some simple double-counting to bound the weight of a cover of the hypergraph that encodes the edge sets of copies of $J$ in $E(K_n)$.

When $J$ has an empty fringe, this simpler version will suffice; in the main case, when $J$ has a non-empty fringe, the argument will be significantly more complicated. The first step is to use Lemma~\ref{lem:emb1} to find a large collection of vertex-disjoint copies of $J_1$, rooted at a vertex in $U$, and with all other vertices in $V_j \setminus S$. We will then use Lemma~\ref{lem:Janson} to prove a technical lemma (Lemma~\ref{step}) that will allow us to extend any family of $i$-gadgets whose fringes don't overlap too much, to a larger collection of $(i+1)$-gadgets with a similar property. Repeatedly applying this lemma, we will build a sufficiently large and well-distributed collection of $(t-1)$-gadgets so that, in our final application of Lemma~\ref{step}, we obtain a sufficiently strong probability bound to allow a union bound over the choices of $X$ and $Y$.

\subsection{Two lemmas that imply Lemma~\ref{embmain}}\label{sec:Janson:applications}

In this section we will use Janson's inequality (in the form of Lemma~\ref{lem:Janson}) to prove the two probabilistic lemmas that we will use to build the $t$-gadgets in Lemma~\ref{embmain}. We will use the first of them in the first step of the construction, to find a large collection of vertex-disjoint copies of $J_1$ rooted at vertices of $U$. In order to state it, let us say that a graph $F$ is \emph{legal} if $F \subset H$ for some $H \in \cH$.

\begin{lemma}\label{lem:emb1}
With high probability, $G \sim G(n,p)$ has the following property for each $j \in [s]$. For every legal graph $J$ with $v(J) \le K$, every $u \in V(J)$, and all sets $\gaap U,S \subset V(G)$ with 
\begin{equation}\label{eq:emb1}
|S| \le \omega^3 \gap |U| \qquad \text{and} \qquad |S| \le \frac{n}{2s},
\end{equation}
there exists a copy of $\gap J$ in $G$ with $\gap u \in U$ and all other vertices in $\gap V_j \setminus S$.
\end{lemma}

\begin{proof} 
Fix a legal graph $J$ with $v(J) \le K$, and a vertex $u \in V(J)$. Now, for each pair of sets $U,S \subset V(G)$ satisfying~\eqref{eq:emb1}, define
 $\cJ_{U,S}$ to be the $e(J)$-uniform hypergraph with vertex set $E(K_n)$ whose hyperedges are formed by the edge-sets of all copies of $J$ in $K_n$ with $u \in U$ and all other vertices in $V_j \setminus S$. We claim that, for each pair $(U,S)$, 
\begin{equation}\label{chJ}
\Pr\big( \gap \cJ_{U,S}\pig[ E(G) \pig] = \emptyset \gap \big) \le \exp\big( - \omega^4 |U| \gaap \big).
\end{equation}
Since $\cJ_{U,S}[E(G)] = \emptyset$ is precisely the event that none of the desired copies of $J$ is present, and $\omega \gg \log n$, so the probability is small enough to allow a union bound over the at most $n^{|U|+|S|}$ choices of $U$ and $S$ (and $J$, $|U|$ and $|S|$), this will suffice to prove the lemma. 

We will prove~\eqref{chJ} using Lemma~\ref{lem:Janson}; to do so, we need to prove a lower bound on $w_q(\cF)$ for every cover $\cF$ of $\cJ_{U,S}$, where $q = p / (4e(J))^2$. 
Let $\cF$ be a minimal cover for $\cJ_{U,S}$, and consider each $F \in \cF$ (which is a set of edges of $K_n$) as a graph with no isolated vertices. Since $\cF$ is minimal, every $F \in \cF$ is a subgraph of $J$, and is therefore legal. By~\eqref{eq:pq}, it follows that
$$n^{v(F)} p^{e(F)} \ge \omega^{8e(F)} m \ge \omega^{8e(F)} n$$
for every $F \in \cF$, since $m \ge n$, and therefore 
\begin{equation}\label{eq:emb1:wqF}
w_q(\cF) = \sum_{F \ina \cF} (4e(J))^{-2e(F)} p^{e(F)} \ge \omega^7 \sum_{F \ina \cF} n^{-v(F)+1}.
\end{equation}
To bound the right-hand side of~\eqref{eq:emb1:wqF}, we just need some simple double-counting. To be precise, since $|V_j \setminus S| \ge n/2s$ and each $F \in \cF$ is contained in at most $n^{v(J)-v(F)}$ copies of $J$, we have
\begin{equation}\label{eq:emb1:doublecounting}
|U| \binom{n/2s}{v(J)-1} \le e\pig( \cJ_{U,S} \pig) \le \sum_{F \ina \cF} n^{v(J)-v(F)}.
\end{equation}
Indeed, the lower bound holds because we have at least one hyperedge for each pair $(u,T)$, where $u \in U$ and $T \subset V_j \setminus S$ with $|T| = v(J) - 1$, and the upper bound holds because $\cF$ covers $\cJ_{U,S}$. It follows from~\eqref{eq:emb1:doublecounting} that  
$$\sum_{F \ina \cF} n^{-v(F)+1} \ge c(J,s) \cdot |U|$$
for some constant $c(J,s) > 0$, and combining this with~\eqref{eq:emb1:wqF}, we obtain
$$w_q(\cF) \ge 8 \omega^4 |U|.$$
By Lemma~\ref{lem:Janson}, it follows that the inequality~\eqref{chJ} holds, as claimed.
\end{proof}

Note that if the $t$-gadget $J$ has no fringe (that is, if $T_t = T_{t-1}$, which implies that $J$ is a component of $H$), then Lemma~\ref{lem:emb1} is already sufficient to prove that the conclusion of Lemma~\ref{embmain} holds with high probability, since the additional properties hold vacuously. We may therefore assume in our second lemma that $T_i \ne T_{i-1}$ for every $i \in [t]$. 


To understand the statement of our second lemma, note first that by applying Lemma~\ref{lem:emb1} repeatedly, we can find a large collection of vertex-disjoint $1$-gadgets rooted at vertices of $U$. Our next task is to extend some of these to $2$-gadgets, and then to $3$-gadgets, and so on. In general, we will be given a collection of $i$-gadgets with certain properties, and be required to find an $(i+1)$-gadget avoiding certain sets of vertices and pairs. In doing so, the fact that our gadgets have no hard extensions will play a crucial role. 

We will use Lemma~\ref{step}, below, for a single step of this process. Let us assume that we have already constructed a large collection of copies of some graph $J$, and that we would like to find an `extension' $L$ of one of these copies. Here, however, we will need the following strengthening of the notion of an easy extension. 

\begin{definition}\label{def:admissible:pair} 
A pair of graphs $(J,L)$ is \emph{admissible} if $L$ is legal, $J$ is an induced subgraph of $L$, and every extension of $V(J)$ in the graph $L$ is easy. 
\end{definition} 

Given an admissible pair $(J,L)$, we will call $V(J)$ and $E(J)$ the \emph{base} vertices and edges, and refer to the remaining vertices and edges of $L$ as \emph{non-base} vertices and edges. 

To motivate this definition, let's quickly observe that it includes consecutive pairs of extensions in a $t$-gadget. To state this precisely, given a $t$-gadget $J$ for $H$ with sequence $\{v\} = T_0 \subset T_1\subset \cdots \subset T_t = V(J)$, let us write $J_i = J[T_i]$ for each $0 \le i \le t$. 

\begin{observation}\label{obs:gadgets:are:admissible}
If $\gap J$ is a $t$-gadget for $H$, then $(J_{i-1},J_i)$ is admissible for each $i \in [t]$.
\end{observation}

\begin{proof}
Recall from Definition~\ref{def:gadgets} that $J$ is an induced subgraph of $H$, and hence $J_{i-1} = J[T_{i-1}]$ is an induced subgraph of $J_i = J[T_i]$, which is an induced subgraph of $H$. Moreover, since $T_{i-1}$ has no hard extensions in $H$, it also has no hard extensions in $J_i \subset H$. 
\end{proof}

Let $(J,L)$ be an admissible pair, and let $\cJ$ be a multi-set of \emph{labelled} copies of $J$ in $K_n$ (we will think of each element of $\cJ$ as a function $\psi \gap\colon V(J) \to V(G)$). We emphasize that, perhaps counterintuitively, we do not require the elements of $\cJ$ to be distinct. Consider the collection of all embeddings of $L$ in $K_n$ whose restriction to $J$ is in $\cJ$. Our plan is to apply Janson's inequality (in certain sub-families of this collection) to bound the probability that we do not have a copy with $E(L) \setminus E(J) \subset E(G)$. In order to do so, we will need to control the number of copies of $J$ that contain a given vertex, or pair of vertices. 

This leads us to another important property of gadgets, which until now we have not mentioned. We will \emph{not} be able to control the degree in $\cJ$ of every vertex; however, we only need to bound the degree of vertices of $J$ that are incident to edges of $E(L) \setminus E(J)$, since the other vertices of $J$ play almost no role in finding suitable extensions. (This is why we cannot define $\cJ$ to be a hypergraph, and instead need to consider labelled copies of $J$.) Recall from Definition~\ref{def:gadgets} that we required our gadgets to satisfy $N_H(T_{i-1}) \subset T_i$ for each $i \in [t]$; that condition was included exactly in preparation for this moment. 
 

To state the lemma, we will need a little notation. Let $\del_L J$ be the set of \emph{external} vertices of $J$, that is, those that have a neighbour in the graph $L$ outside $V(J)$. Now define
\begin{equation}\label{def:dstar}
d^*_\cJ(v) = \big| \big\{ \psi \in \cJ: v \in \psi\pig( \del_L J \pig) \big\} \big|
\end{equation}
to be the \emph{external degree} of the vertex $v$ in $\cJ$ (counting with multiplicity), and similarly
\begin{equation}\label{def:dstar:co}
d^*_\cJ(v,w) = \big| \big\{ \psi \in \cJ : v, w \in \psi\pig( \del_L J \pig) \big\} \big|
\end{equation}
to be the \emph{external co-degree} of the pair of vertices $\{v,w\}$. We will need to control the maximum degree and co-degree of $\cJ$, so define
$$\Delta^*(\cJ) = \max_{\substack{\\[+0.1ex] v \ina V(G)}} d^*_{\cJ}(v) \qquad \text{and} \qquad \Delta^*_2(\cJ) = \max_{\substack{\\[0.1ex] v,w \ina V(G)\\ v \ne w}} d^*_{\cJ}(v,w).$$
Recall that $V(G) = V_1 \cup \cdots \cup V_s$ is a fixed partition into sets of size $n/s$. The following lemma is the second and final property that we will require $G \sim G(n,p)$ to satisfy. 

\begin{lemma}\label{step}
With high probability, $G \sim G(n,p)$ has the following property for each $j \in [s]$. For every  admissible pair $(J,L)$ with $v(L) \le K$, every multi-set $\cJ$ of labelled copies of $J$ in $K_n$ with
\begin{equation}\label{stepconds}
e(\cJ) \le m, \qquad \Delta^*(\cJ) \le \frac{K^2 \gap e(\cJ)}{n} + 1 \qquad \text{and} \qquad \Delta^*_2(\cJ) \le 1,
\end{equation}
and all sets $S \subset V(G)$ and $Y \subset E(K_n)$ with
$$|S| \le \frac{n}{2s} \qquad \text{and} \qquad |S| + |Y| \le \omega^3 \cdot e(\cJ),$$
there exists a copy of $(J,L)$ whose base is an element of $\cJ$, with the non-base edges in $G$, and such that the non-base vertices are in $V_j \setminus S$ and avoid $Y$. 
\end{lemma}

\begin{proof}
Fix $(J,L)$, $\cJ$, $S$ and $Y$ as in the lemma, and let $\cL = \cL_{\cJ \hspace{-0.03cm},\gaap S,\gap Y}$ be the hypergraph on $E(K_n)$ whose hyperedges are the images (edge-sets) of $E(L) \setminus E(J)$ for each labelled copy of $L$ such that the base is in $\cJ$, and the non-base vertices are in $V_j \setminus S$ and avoid $Y$. We claim that
\begin{equation}\label{eq:chL}
\Pr\big( \cL_{\cJ \hspace{-0.03cm},\gaap S,\gap Y}\pig[ E(G) \pig] = \emptyset \big) \le \exp\big( - \omega^4 \gaap e(\cJ) \big).
\end{equation}
Since the event on the left-hand side holds if and only if none of the desired copies of $(J,L)$ is present, and the probability is small enough for a union bound over the $n^{O(e(\cJ))}$ choices for $\cJ$, the at most $n^{|S|+2|Y|}$ choices for $S$ and $Y$, the $n^{O(1)}$ choices of $e(\cJ)$, $|S|$ and $|Y|$, and the $O(1)$ choices for $(J,L)$, this will suffice to prove the lemma. 

We will again apply Lemma~\ref{lem:Janson}, so let $\cF$ be a minimal cover of $\cL$, and consider each $F \in \cF$ (which is a set of edges of $K_n$) as a graph with no isolated vertices. Since $\cF$ is minimal, every $F \in \cF$ is a subgraph of $L$, and is therefore legal. By~\eqref{eq:pq}, it follows that
\begin{equation}\label{eq:step:Fpq}
n^{v(F)} p^{e(F)} \ge \omega^{8e(F)} m
\end{equation}
for every $F \in \cF$. Our task is to show that  
\begin{equation}\label{eq:emb2:wqF}
w_q(\cF) = \sum_{F \ina \cF} O(1)^{-e(F)} p^{e(F)} \ge 8\omega^4 e(\cJ),
\end{equation}
where $q = \Theta(p)$, since this will then imply~\eqref{eq:chL}, by Lemma~\ref{lem:Janson}.

We will prove~\eqref{eq:emb2:wqF} by double-counting labelled copies of $(J,L)$ such that the base is in $\cJ$ and the extension is in $\cL$ (counting with multiplicity, as usual). The lower bound will be easy, as before, but for the upper bound we will need to consider three cases, depending on whether $F \in \cF$ has zero, one, or at least two vertices in the base.   

To prove a lower bound on the number of copies of $(J,L)$, observe that given an element of $\cJ$ (which is a labelled copy of $J$) with vertex set $A$, any combination of $v(L) - v(J)$ vertices of $V_j \setminus \pig( S \cup A \pig)$ that does not contain a pair in $Y$  gives at least one extension in $\cL$. Since 
$$\pig| V_j \setminus \pig( S \cup A \pig) \pig| \ge \frac{n}{s} - |S| - O(1) \ge \frac{n}{4s} \qquad \text{and} \qquad |Y| \le m = o(n^2),$$ 
it follows that there are at least
\begin{equation}\label{Slower}
\frac{e(\cJ)}{2} \binom{n/4s}{v(L) - v(J)} \ge \gaap c(L,s) \cdot n^{v(L) - v(J)} \gap e(\cJ)
\end{equation}
copies of $(J,L)$ with the required properties, for some constant $c(L,s) > 0$.

To prove an upper bound, we will use the fact that $\cF$ is a cover of $\cL$, and show, for each $F \in \cF$, that at most 
\begin{equation}\label{eq:step:cases:sum}
n^{v(L) - v(J)} p^{e(F)} \omega^{-6e(F)}
\end{equation}
copies of $(J,L)$ with the required properties are covered by $F$. To prove~\eqref{eq:step:cases:sum}, we will split into three cases, according to the number of base vertices in $V(F)$. The key observation is that if $v \in V(F)$ is a base vertex in a copy of $(J,L)$ that is covered by $F$, then $v$ must be an external vertex, since all edges of $F$ are non-base edges. 

\medskip
\noindent Case 1: The base vertices are disjoint from $V(F)$.  
\medskip

There are at most
$$e(\cJ) \cdot n^{v(L) - v(J) -v(F)}$$
copies of $(J,L)$ covered by $F$ such that the base vertices do not intersect $V(F)$. Indeed, given $F$ and an element of $\cJ$, it only remains to choose the other $v(L) - v(J) -v(F)$ vertices.
 
\pagebreak
\noindent Case 2: There is exactly one base vertex in $V(F)$. 
\medskip

There are at most $v(F)$ choices for the common vertex $v$, and at most $\Delta^*(\cJ)$ choices for an element of $\cJ$ that contains $v$ as an external vertex. 
It then remains to choose the other $v(L) - v(J) - \pig( v(F) - 1 \pig)$ vertices. There are therefore at most
$$v(F) \cdot \Delta^*(\cJ)\cdot n^{v(L) - v(J) - v(F) + 1}$$
copies of $(J,L)$ covered by $F$ such that exactly one base vertex is contained in $V(F)$.

\medskip
\noindent Case 3: There are at least two base vertices in $V(F)$. 
\medskip

For each $2 \le r \le v(F)$, there are at most
$$\binom{v(F)}{2} n^{v(L) - v(J) -v(F) + r}$$
copies of $(J,L)$ covered by $F$ such that exactly $r$ base vertices are contained in $V(F)$, since at most $\Delta^*_2(\cJ) \le 1$ elements of $\cJ$ contain any given pair of vertices of $F$ as external vertices, and after choosing an element of $\cJ$ containing $r$ vertices of $V(F)$, it only remains to choose the other $v(L) - v(J) - \pig( v(F) - r \pig)$ vertices.

\medskip

To deduce~\eqref{eq:step:cases:sum}, recall that $\Delta^*(\cJ) \le 1 + K^2 e(\cJ) / n$, and from~\eqref{eq:step:Fpq} that 
$$n^{v(F)} p^{e(F)} \ge \omega^{8e(F)} m.$$
It follows that the number of copies of $(J,L)$ counted in the first two cases is at most 
$$n^{v(L) - v(J)} p^{e(F)} \omega^{-7e(F)} \cdot \frac{n + e(\cJ)}{m}.$$
In the third case, since $F \subset L$ and $J$ has no hard extensions inside $L$, we have 
$$n^{v(F) - r} p^{e(F)} \ge \omega^{7e(F)},$$
by~\eqref{def:extgood}. It follows that the number of copies of $(J,L)$ counted in the third case is at most
$$O\big( n^{v(L) - v(J)} p^{e(F)} \omega^{-7e(F)} \big).$$
Since $m \ge n$ and $e(\cJ) \le m$, we obtain~\eqref{eq:step:cases:sum}, as claimed. 

Since $\cF$ is a cover of $\cL$, it follows from~\eqref{eq:step:cases:sum} that there are at most 
$$n^{v(L) - v(J)} \sum_{F \ina \cF} p^{e(F)} \omega^{-6e(F)}$$
labelled copies of $(J,L)$ such that the base is in $\cJ$ and the extension is in $\cL$. Combining this with the lower bound~\eqref{Slower} on the same quantity, it follows that  
$$e(\cJ) \le \sum_{F \ina \cF} p^{e(F)} \omega^{-5e(F)} \le 8^{-1} \omega^{-4} w_q(\cF),$$
so~\eqref{eq:emb2:wqF} holds. By Lemma~\ref{lem:Janson}, it follows that the inequality~\eqref{eq:chL} holds, as claimed.
\end{proof}

\subsection{Deducing Lemma~\ref{embmain} from Lemmas~\ref{lem:emb1} and~\ref{step}}\label{sec:embmaim:proof}

We will next show that if $G$ satisfies the conclusions of Lemmas~\ref{lem:emb1} and~\ref{step}, then deterministically it also satisfies the conclusion of Lemma~\ref{embmain}. To prove this, we will build a large multi-set of well-distributed $i$-gadgets for each $1 \le i \le t - 1$ in turn, using Lemma~\ref{lem:emb1} when $i = 1$ and Lemma~\ref{step} for each subsequent step $i \to i + 1$.  Unlike in Section~\ref{sec:Janson:applications}, here we will need $\omega = n^\eps$.

\begin{proof}[Proof of Lemma~\ref{embmain}] 
Let $J$ be a $t$-gadget for $H \in \cH$, and recall from Definition~\ref{def:gadgets} that there exists a nested sequence 
$$\{v\} = T_0 \subset T_1\subset \cdots \subset T_t = V(J)$$ 
of subsets of $V(J)$ such that 
$$N_H\pig( T_{i-1} \pig) \subset T_i \qquad \text{and} \qquad T_i \gap\text{ has no hard extensions in } H$$
for each $1 \le i \le t$. Now, let $U,S,X \subset V(G)$ and $Y \subset E(K_n)$ with 
\begin{equation}\label{eq:embmain:assumptions}
|S| \le \omega^2 \gap |U|, \qquad |S| + |X| \le \frac{n}{4s} \qquad \text{and} \qquad |Y| \le m.
\end{equation}
We will show that if $G$ satisfies the conclusions of Lemmas~\ref{lem:emb1} and~\ref{step}, then for each $j \in [s]$ there (deterministically) exists a copy of $J$ in $G$, rooted at some $u \in U$ and with all other vertices in $V_j \setminus S$, such that $T_t \setminus T_{t-1}$ contains no element of $X$ or $Y$.

Observe first that if the fringe of $J$ is empty (that is, if $T_t = T_{t-1}$), then the existence of a copy $J$ with the required properties follows immediately from  Lemma~\ref{lem:emb1}, since the empty set automatically contains no element of $X$ or $Y$. We may therefore assume that $T_t \ne T_{t-1}$, and therefore that $T_i \ne T_{i-1}$ for every $i \in [t]$. Indeed, if $T_i = T_{i-1}$ then it follows from Definition~\ref{def:gadgets} that $N_H\pig( T_{i-1} \pig) \subset T_{i-1}$, and hence $T_t = T_{i-1}$, since $J$ is connected. 

We next claim that if 
$G$ satisfies the conclusion of Lemma~\ref{lem:emb1} for the graph $J_1 = J[T_1]$, then there exists a collection of 
\begin{equation}\label{eq:a1}
 a_1 = \bigg\lceil \frac{|U|}{K^2} \bigg\rceil
\end{equation}
vertex-disjoint labelled copies of $J_1$, each rooted at a different vertex of $U$, and with all other vertices in $V_j \setminus S$. To see this, let $\cJ_1$ be a maximal collection of such copies, and let 
$$Z = \bigcup_{\psi \ina \cJ_1} \psi(J_1)$$
be the set of vertices covered by elements of $\cJ_1$. Now, observe that $e(\cJ_1) \ge |Z|/|T_1|$, so if
\begin{equation}\label{eq:embmain:Z}
|Z| \ge \min\bigg\{ \frac{|U|}{2}, \frac{n}{4s} \bigg\} \ge \frac{|U|}{K},
\end{equation}
then, since $v(J_1) = |T_1| \le K$, we have 
$$e(\cJ_1) \ge \frac{|Z|}{|T_1|} \ge \frac{|U|}{K^2},$$ 
as claimed. If~\eqref{eq:embmain:Z} does not hold, however, then the sets $U' = U \setminus Z$ and $S' = S \cup Z$ satisfy \pagebreak
$$|S'| \le |S| + |Z| \le \omega^3 \gap |U'| \qquad \text{and} \qquad |S'| \le \frac{n}{2s},$$
by~\eqref{eq:embmain:assumptions}, and we may therefore apply Lemma~\ref{lem:emb1} to $U'$ and $S'$ to obtain a copy of $J$ in $G$, with $u \in U'$ and all other vertices in $V_j \setminus S'$, contradicting the maximality of $\cJ_1$. 
 
Now, for each $1 \le i \le t - 2$, define 
\begin{equation}\label{def:ai}
a_{i+1} = \min\big\{ \big\lfloor n^{\eps} a_i \big\rfloor, m \big\},
\end{equation}
and suppose that, for some $1 \le i \le t - 2$, we have found a multi-set $\cJ_i$ of labelled copies of $J_i$ in $G$, each with the root in $U$ and all other vertices in $V_j \setminus S$, with the properties that
\begin{equation}\label{indH}
e(\cJ_i) = a_i, \qquad \Delta^*(\cJ_i) \le \frac{K^2 a_i}{n} + 1 \qquad \text{and} \qquad \Delta_2^*(\cJ_i) \le 1,
\end{equation}
where the degree bounds refer to the external vertices of the pair $(J_i,J_{i+1})$. Note also that the family $\cJ_1$ satisfies~\eqref{indH}, since the copies of $J_1$ are vertex-disjoint.

Now, let $\cJ_{i+1}$ be a maximal multi-set of labelled copies of $J_{i+1}$ in $G$, each with the root in $U$ and all other vertices in $V_j \setminus S$, such that  
\begin{equation}\label{eq:Jplusone:properties}
\Delta^*(\cJ_{i+1}) \le \frac{K^2 a_{i+1}}{n} + 1 \qquad \text{and} \qquad \Delta_2^*(\cJ_{i+1}) \le 1,
\end{equation}
where the degree bounds refer to the external vertices of the pair $(J_{i+1},J_{i+2})$, and suppose for a contradiction that $e(\cJ_{i+1}) < a_{i+1}$. Observe that these external vertices all lie in the set $T_{i+1} \setminus T_i$, since $N_H\pig( T_i \pig) \subset T_{i+1}$ (see Definition~\ref{def:gadgets}). Let 
\begin{equation}\label{def:Sstar}
S^* =  \big\{ v \in V(G) : d^*_{\cJ_{i+1}}(v) \ge K^2 a_{i+1}/n \big\}
\end{equation}
be the set of `saturated' vertices in $\cJ_{i+1}$. We apply Lemma~\ref{step} to the pair $(J_i,J_{i+1})$, which is admissible by Observation~\ref{obs:gadgets:are:admissible}, the collection $\cJ_i$, and the sets 
\begin{equation}\label{def:Yprime}
S' = S \cup S^* \qquad \text{and} \qquad Y' = \big\{ vw \in E(K_n) :  d^*_{\cJ_{i+1}}(v,w) = 1 \big\}.
\end{equation}
We claim that
\begin{equation}\label{eq:S'Y'}
|S'| \le \frac{n}{2s} \qquad \text{and} \qquad |S'| + |Y'| \le \omega^3 \cdot e(\cJ_i).
\end{equation}
If this holds, then by Lemma~\ref{step} there exists a copy of $J_{i+1}$ in $G$, extending some member of $\cJ_i$, with the root in $U$ and all other vertices in $V_j \setminus S$, and such that the non-base vertices of $J_{i+1}$ avoid $S^*$ and $Y'$. It follows that we can add this copy of $J_{i+1}$ to the multi-set $\cJ_{i+1}$ without violating the conditions~\eqref{eq:Jplusone:properties}, contradicting the maximality of $\cJ_{i+1}$. 

To verify \eqref{eq:S'Y'}, first note that, by the definitions~\eqref{def:dstar} and~\eqref{def:Sstar} of $d^*_{\cJ_{i+1}}(v)$ and $S^*$, and recalling from Definition~\ref{def:gadgets} that $|T_{i+1}| \le K$, we have
$$e(\cJ_{i+1}) \ge \frac{1}{|T_{i+1}|} \sum_{v \ina V(G)} d^*_{\cJ_{i+1}}(v) \ge \frac{|S^*|}{|T_{i+1}|} \cdot \frac{K^2a_{i+1}}{n} \ge |S^*|\cdot \frac{K a_{i+1}}{n}.$$
Since we assumed that $e(\cJ_{i+1}) < a_{i+1}$, it follows that $|S^*| \le n/K \le n/(4s)$, and together with the bound $|S| \le n/(4s)$ from~\eqref{eq:embmain:assumptions}, this gives the first part of \eqref{eq:S'Y'}. 

For the second part, note that, by the definitions~\eqref{def:dstar:co} and~\eqref{def:Yprime} of $d^*_{\cJ_{i+1}}(v,w)$ and $Y'$,
$$e(\cJ_{i+1}) \ge \frac{1}{|T_{i+1}|^2} \sum_{vw \ina E(K_n)} d^*_{\cJ_{i+1}}(v,w) \ge \frac{|Y'|}{K^2}.$$
Since we assumed that $e(\cJ_{i+1}) < a_{i+1}$, and recalling that $a_{i+1} \le n^\eps a_i$, it follows that 
$$|Y'| \le K^2 \gap e(\cJ_{i+1}) < K^2 \gap a_{i+1} \le n^{2\eps} a_i.$$
Next, note that $d^*_{\cJ_{i+1}}(v) \ge 1$ for each $v \in S^*$, and therefore 
$$e(\cJ_{i+1}) \ge \frac{1}{|T_{i+1}|} \sum_{v \ina V(G)} d^*_{\cJ_{i+1}}(v) \ge \frac{|S^*|}{|T_{i+1}|} \ge \frac{|S^*|}{K},$$ 
and recall from~\eqref{eq:embmain:assumptions} that $|S| \le \omega^2 \gap |U| = O\pig( n^{2\eps} a_i \pig)$, since $a_i \ge a_1 = \Omega(|U|)$, by~\eqref{eq:a1} and~\eqref{def:ai}. Once again using our assumption that $e(\cJ_{i+1}) < a_{i+1}$, we deduce that
$$|S'| + |Y'| \le K e(\cJ_{i+1}) + |S| + |Y'| = O\big( a_{i+1} + n^{2\eps} a_i \big) = O\big( n^{2\eps} e(\cJ_i) \big),$$
since $e(\cJ_i) = a_i \ge n^{-\eps} a_{i+1}$, by~\eqref{def:ai}. Since $\omega = n^\eps$, this completes the proof of \eqref{eq:S'Y'} and hence of the inductive hypothesis. 

Finally, having constructed $\cJ_{t-1}$ as above, we apply Lemma~\ref{step} one final time, to find a single extension that avoids $S \cup X$ and $Y$. To do so, we only need to check that 
$$|S| + |X| \le \frac{n}{2s} \qquad \text{and} \qquad e(\cJ_{t-1}) \ge a_{t-1} \ge n^{-3\eps} \big( |S| + |X| + |Y| \big),$$
which both follow from~\eqref{eq:embmain:assumptions}, since $a_{t-1} = m \ge n$, by our choice of $t = \lceil 3/\eps \rceil$. Hence, by Lemma~\ref{step}, we obtain a copy of $J$ with the required properties. 
\end{proof}

\subsection{The proof of Lemma~\ref{preembed:again}}\label{sec:preembed:final}

The final step is to deduce Lemma~\ref{preembed:again} from Lemmas~\ref{lem:many:gadgets} and~\ref{embmain}. Our aim is to find in $G$ a collection of copies of $J$, the $t$-gadget for $H$ given by Lemma~\ref{lem:many:gadgets}, that cover the set $X$, and whose fringes avoid $X$ and $Y$. We would like to find these copies of $J$ greedily, but in order to apply Lemma~\ref{embmain} we need a large set $U$ of potential roots, and so a naive greedy approach will get stuck near the end. 

To overcome this issue, we will find the copies of $J$ in $s$ rounds, using one of the sets $V_j$ to cover all but an $n^{-\eps}$-proportion of the remaining vertices of $X$ in each round. Within a round we can guarantee that the copies of $J$ are disjoint, but we cannot completely avoid copies of $J$ found in earlier rounds. However, we \emph{can} avoid the as-yet uncovered vertices of $X$, and since the remaining vertices are in $V_j$, this guarantees that the only intersections between copies of $J$ occur at the root of the copy found first. This then allows us to choose (in reverse order) a sub-family of vertex-disjoint copies of $J$ with the desired properties.

\begin{proof}[Proof of Lemma~\ref{preembed:again}]  
Let $H \in \cH$, recall that $t = \ceil{3/\eps}$, and let $J$ be the $t$-gadget for $H$ given by Lemma~\ref{lem:many:gadgets}. Let $W_1,\ldots,W_{\delta n}$ be the vertex sets of $\delta n$ copies of $J$ in $H$, with $d_H(W_i,W_j) \ge D$ for each $1 \le i < j \le \delta n$. Our suitable set $W \subset V(H)$ (see Definition~\ref{def:good:set}) will be the union of $W_1$,\ldots,$W_{\ell}$ for some $\ell \le \delta n$. Observe that, by Definition~\ref{def:gadgets} and~\eqref{def:constants}, for each $1 \le i \le \delta n$ we have $|W_i| \le K$, and also $W_i$ has no hard extensions in $H$. 

Now let $G \sim G(n,p)$, and let $X \subset V(G)$ and $Y \subset E(K_n)$ with $|X| \le \delta n$ and $|Y| \le m$. We will show that if $G$ satisfies the conclusion of Lemma~\ref{embmain}, then (deterministically) there exists an injection $\phi \gaap\colon W \to V(G)$ with 
$$\phi(H[W]) \subset G, \qquad X \subset \phi\pig( W_\bullet \pig) \qquad \text{and} \qquad \big\{ \phi(v), \phi(w) \big\} \not\in Y$$
for every $v,w \in \del W_i$ and every $i \in [\ell]$.
Recall that $s = \ceil{1/\eps}$, and that $V(G) = V_1 \cup \cdots \cup V_s$ is a fixed partition of the vertices of $G$ into sets of size $n/s$. The following claim provides us with (a super-set of) the collection of copies of $J$ in $G$ that we will use to embed $W$. 

\begin{claim}\label{claim:preembed}
There exist families $\cF_1,\ldots,\cF_s$ of copies of $J$ in $G$ such that: 
\begin{itemize}
\item[$(i)$] The copies of $J$ in $\cF_j$ are vertex disjoint for each $j \in [s]$.\smallskip 
\item[$(ii)$] Each $v \in X$ is the root of exactly one $J \in \cF_1 \cup \ldots \cup \cF_s$, so the sets
$$X_j = \big\{ v \in X : v \text{ is the root of some } J \in \cF_j \big\}$$
form a partition $X = X_1 \cup \cdots \cup X_s$ of $X$.\smallskip 
\item[$(iii)$] For each $j \in [s]$ and $J \in \cF_j$, the fringe of $J$ avoids $X$ and $Y$, and 
$$V(J) \setminus \{v\} \subset V_j \setminus \big( X_j \cup X_{j+1} \cup \cdots \cup X_s \big),$$
where $v$ is the root of $J$.
\end{itemize}
\end{claim}

\begin{proof}
We will construct the families $\cF_j$ inductively, claiming that after $r$ rounds the set
$$R_r = \big\{ v \in X : v \text{ is not a root of any } J \in \cF_1 \cup \cdots \cup \cF_r \big\}$$
of remaining vertices of $X$ satisfies $|R_r| \le n^{-\eps} |R_{r-1}|$ for each $r \in \N$. In particular, this implies that we complete our covering of $X$ with roots after at most $s$ rounds.

Suppose we have already constructed families $\cF_1,\ldots,\cF_{r-1}$ satisfying $(i)$, and with 
$$V(J) \setminus \{v\} \subset V_j \setminus R_{j-1}$$ 
for all $J\in \cF_j$ and $j \in [r-1]$. Let $\cF_r$ be a maximal family of disjoint copies of $J$ rooted in $R_{r-1}$ whose fringes avoid $X$ and $Y$, and whose non-root vertices are all in $V_r \setminus R_{r-1}$. Suppose, for a contradiction, that $|R_r| > n^{-\eps} |R_{r-1}|$, and apply Lemma~\ref{embmain} with 
$$U = R_r, \qquad S = R_{r-1} \cup \bigcup_{J \ina \cF_r} V(J), \qquad X = X \qquad \text{and} \qquad Y = Y.$$ 
\vskip-0.2cm \noindent Since
$$|S| \le (K+1)|R_{r-1}| \le (K+1)|X| \le \frac{n}{8s} \qquad \text{and} \qquad |U| \ge n^{-\eps} |R_{r-1}| \ge n^{-2\eps} |S|,$$ 
it follows from Lemma~\ref{embmain} that there exists a copy of $J$ in $G$, rooted in $U$, with all other vertices in $V_r \setminus S$, and whose fringe avoids $X$ and $Y$. But the existence of this copy of $J$ contradicts the maximality of $\cF_r$, and we therefore have $|R_r| \le n^{-\eps} |R_{r-1}|$, as required. This completes the induction step, and hence the proof of the claim.
\end{proof}

It only remains to choose which copies of $J \in \cF_1 \cup \cdots \cup \cF_s$ to use to envelop $X$. We will choose these greedily in reverse order, starting with $\cF_s$. The key observation is that if some $J \in \cF_i$ and $J' \in \cF_j$ intersect with $i < j$, then the sets  
$$V(J) \setminus \{ v \} \subset V_i \setminus X_j \qquad \text{and} \qquad V(J') \subset V_j \cup X_j$$
are disjoint, and therefore $v$, the root of $J$, is the only possible common vertex of $J$ and $J'$.

To spell out the details, let $r \in [s]$, and suppose we have so far chosen sub-families $\cF'_i \subset \cF_i$ for each $i \in \{r+1,\ldots,s\}$ such that 
\begin{itemize}
\item[$(a)$] the copies of $J$ in $\cF'_{r+1} \cup \cdots \cup \cF'_s$ are vertex disjoint, and\smallskip
\item[$(b)$] every $v \in X_{r+1} \cup \cdots \cup X_s$ is contained in some $J \in \cF'_{r+1} \cup \cdots \cup \cF'_s$. 
\end{itemize}
To construct the family $\cF'_r \subset \cF_r$, simply define\vskip-0.3cm 
\begin{equation}\label{def:Yr}
U_r = X_r \setminus \bigcup_{i \eqa r + 1}^s \bigcup_{J \ina \cF'_i} V(J)
\end{equation}
to be the set of as yet uncovered vertices of $X_r$, and let 
\begin{equation}\label{def:Fr:prime}
\cF'_r = \big\{ J \in \cF_r : \gap \text{the root of $J$ is in $U_r$} \gap \big\}.
\end{equation}
It follows from part~$(a)$ of our inductive assumption, the observation above, and Claim~\ref{claim:preembed}$(i)$ that the copies of $J$ in $\cF'_r \cup \cdots \cup \cF'_s$ are vertex disjoint, since the root of each $J \in \cF'_r$ is in $U_r$, and is therefore not contained in any $J' \in \cF'_{r+1} \cup \cdots \cup \cF'_s$, by~\eqref{def:Yr}. Moreover, we have\vskip-0.25cm 
$$X_r \cup \cdots \cup X_s \subset \bigcup_{i \eqa r}^s \bigcup_{J \ina \cF'_i} V(J),$$
by our inductive assumption, and since the graphs $J \in \cF'_r$ cover the set $U_r$, by Claim~\ref{claim:preembed}$(ii)$ and~\eqref{def:Fr:prime}. This completes the induction step, and we hence obtain a family $\cF = \cF'_1 \cup \cdots \cup \cF'_s$ of vertex-disjoint copies of $J$ that cover $X$, and whose fringes avoid $X$ and $Y$. 

Finally, let $\ell = |\cF|$, let $W_1,\ldots,W_\ell$ be the first $\ell$ well-separated copies of $J$ in $H$ found earlier, set $W = W_1 \cup \cdots \cup W_\ell$, and define $\phi$ by embedding each $W_i$ in a different $J \in \cF$. Note that $W$ is suitable, by Definition~\ref{def:good:set} and our observations earlier, and that $|W| \le K |X|$, since $v(J) \le K$. Observe also that $\phi$ is an injection, since the $J \in \cF$ are vertex-disjoint, and that 
$$\phi(H[W]) \subset G, \qquad X \subset \phi\pig( W_\bullet \pig) \qquad \text{and} \qquad \big\{ \phi(v), \phi(w) \big\} \not\in Y$$
for every $v,w \in \del W_i$ and every $i \in [\ell]$, since the $J \in \cF$ cover $X$, and each $J \in \cF$ is a subgraph of $G$ whose fringe avoids $X$ and $Y$. This completes the proof of Lemma~\ref{preembed:again}. 
\end{proof}



\begin{remark}
Note that we used the bound $\omega \ge n^\eps$ in three different places in the proof of Lemma~\ref{preembed}: in the proof of Lemma~\ref{closure}, to find a set $S \subset T \subset V(H)$ with no hard extensions and with $|T| \le \pig( 2 / \eps \pig) |S|$; in Section~\ref{sec:embmaim:proof}, to ensure that $e(\cJ_{i+1}) \ge n^\eps \cdot e(\cJ_i)$ for each $i \in [t-2]$, so that $e(\cJ_{t-1}) \ge m$; and in Section~\ref{sec:preembed:final} to show that $|R_r| \le n^{-\eps} |R_{r-1}|$, and hence that we cover $X$ in at most $s$ rounds. The third of these uses was mainly for convenience, but removing the others seems non-trivial.
\end{remark}

\section{Applying the Lu--Sz\'ekely Local Lemma}\label{sec:local}

Our aim in this section is to prove Lemma~\ref{cover}, whose statement is purely deterministic, using the Lu--Sz\'ekely Local Lemma (Lemma~\ref{LSzLL}). Recall that
$$\cF_H(G) = \big\{ E(H') \setminus E(G) : H' \cong H \big\},$$
where $H'$ runs over all copies of $H$ with vertex set $V(G)$. For the reader's convenience, let us recall the statement of Lemma~\ref{cover}.

\begin{lemma}\label{cover:again}
If a graph $\gap G$ with $n$ vertices is $(\delta n,m)$-good for embedding $\gap H \in \cH$, then 
$$w_q(\cC) \ge \delta m$$
for every cover $\gaaap \cC$ of $\gaap \cF_H(G)$, where $q = \omega^{-6} p$.
\end{lemma}

Since the details of the proof of Lemma~\ref{cover:again} are somewhat involved, we will begin by giving an outline of the argument. Let $\cC$ be a cover of $\cF_H(G)$ that minimises $w_q(\cC)$, and suppose that $w_q(\cC) < \delta m$. Our task is to show that there is a copy $H'$ of $H$ such that $E(H') \setminus E(G)$ contains no $C \in \cC$, giving the required contradiction. 

To do so, we will first use our assumption that $G$ is $(\delta n,m)$-good for embedding $H$ (see Definition~\ref{def:G:embedding}) to produce a partial embedding $\phi$ that envelops a set $X$ of bad vertices, and avoids a set $Y$ of bad pairs, and then use the Lu--Sz\'ekely Local Lemma to extend this to a full embedding of $H$ with the desired property. To define the sets $X$ and $Y$, let us think of each $C \in \cC$ as a graph with no isolated vertices, write $v \in C$ if some edge in $C$ contains the vertex $v$, and define
\begin{equation}\label{def:Cv:Cuv}
\cC_v = \big\{ C \in \cC : v \in C \big\} \qquad \text{and} \qquad \cC_{u,v} = \big\{ C \in \cC : u,v \in C \big\}
\end{equation}
for vertices $u,v \in V(G)$. Now, let
\begin{equation}\label{def:X}
X = \big\{ v \in V(G) : w_{q/2}\pig( \cC_v \pig) \ge m/n \big\}
\end{equation}
be the set of `bad vertices' for $\cC$, and let
\begin{equation}\label{def:Y}
Y = \big\{ uv \in E(K_n) : w_{q/2}\pig( \cC_{u,v} \pig) \ge 1 \big\}
\end{equation}
be the set of `bad pairs' for $\cC$. The first step is to show that $X$ and $Y$ are small enough that $G$ contains a good embedding that envelops $X$ and avoids $Y$. 


\begin{observation}\label{lem:XY:small}
$|X| \le \delta n$ and $|Y| \le 2\delta m$. 
\end{observation}

\begin{proof}
Since $w_{q/2}\pig( \cC_v \pig) \ge m/n$ for every $v \in X$, we have
$$|X| \cdot \frac{m}{n} \le \sum_{v \ina V(G)} w_{q/2}(\cC_v) = \sum_{v \ina V(G)} \sum_{C \inc \cC \gap : \gaaap v \ina C} (q/2)^{e(C)},$$
by the definition of $w_{q/2}(\cC_v)$ (see~\eqref{def:wq} and~\eqref{def:Cv:Cuv}). Swapping the order of summation, and noting that $v(C) \le 2e(C)$ (since $C$ has no isolated vertices) and that $w_q(\cC) \le \delta m$, it follows that
$$|X| \cdot \frac{m}{n} \le \sum_{C \inc \cC} v(C)(q/2)^{e(C)} \le \sum_{C \inc \cC} 2 e(C)(q/2)^{e(C)} \le \sum_{C \inc \cC} q^{e(C)} = w_q(\cC) \le \delta m,$$
and hence $|X| \le \delta n$, as claimed. Similarly, since $w_{q/2}\pig( \cC_{u,v} \pig) \ge 1$ for every $uv \in Y$, we have
$$|Y| \le \sum_{uv \ina Y} w_{q/2}(\cC_{u,v}) = \sum_{uv \ina Y} \sum_{C \inc \cC \gap : \gaaap u,v \ina C} (q/2)^{e(C)} \le \sum_{C \inc \cC} \binom{2e(C)}{2} (q/2)^{e(C)}$$
by the definition~\eqref{def:Cv:Cuv} of $\cC_{u,v}$. Since ${2x \choose 2} 2^{-x} \le 2$ for all $x \in \N$, it follows that  
$$|Y| \le 2 \sum_{C \inc \cC} q^{e(C)} = 2 w_q(\cC) \le 2\delta m,$$
as claimed. 
\end{proof}

Recalling that $\delta = o(1)$, it follows from Observation~\ref{lem:XY:small} that $|X| \le \delta n$ and $|Y| \le m$, and therefore, by Definition~\ref{def:G:embedding} and since $G$ is $(\delta n,m)$-good for embedding $H$, there exists a suitable set $W \subset V(H)$ with $|W| \le K\delta n \le n/2$ and an embedding $\phi_0 \gaap \colon W \to V(G)$ with $\phi_0\pig( H[W] \pig) \subset G$ that envelops $X$ and avoids $Y$. In particular, by Definition~\ref{def:good:set}, there exists a partition $W = W_1 \cup \cdots \cup W_\ell$ into sets of size at most $K$ such that:
\begin{itemize}
\item[$(i)$] $d_H(W_i,W_j) \ge D = 4K / \eps$ for each $1 \le i < j \le \ell$, and\smallskip
\item[$(ii)$] each set $W_i$ has only easy extensions in $H$.  
\end{itemize}
Moreover, by Definition~\ref{def:envelops:and:avoids} we have
\begin{equation}\label{eq:envelops:and:avoids} 
X \subset \phi_0\pig( W_\bullet \pig) \qquad \text{and} \qquad \big\{ \phi_0(u), \phi_0(v) \big\} \not\in Y
\end{equation}
for every $u,v \in \del W_i$ and every $i \in [\ell]$.
Let us call vertices of $W$ and of $\phi_0(W)$ \emph{root vertices}; all other vertices are \emph{non-root vertices}. 

To prove Lemma~\ref{cover}, it will suffice to prove the following lemma.

\begin{lemma}\label{lem:extending:phi}
The embedding $\phi_0$ can be extended to a bijection $\phi \colon V(H) \to V(G)$ such that the graph
\begin{equation}\label{def:F}
F = E(\phi(H)) \setminus E(G) \in \cF_H(G)
\end{equation}
contains no $C \in \cC$.
\end{lemma}

We will prove Lemma~\ref{lem:extending:phi} by extending $\phi_0$ uniformly at random, so that $\phi$ restricted to $W^\cc$ is a random bijection between $V(H)\setminus W$ and $V(G) \setminus \phi_0(W)$, and applying Lemma~\ref{LSzLL}. The  `good event' $\cG$ that we wish to show has positive probability is that the (random) graph $F$ defined in~\eqref{def:F} contains no $C \in \cC$. If this fails, then there is some $C \in \cC$ contained in $F$, and hence there exists a subgraph $B \subset H$ with $\phi(B) = C$. 

Before defining our bad events precisely, let us make a simple but important observation. 

\smallskip
\pagebreak

\begin{observation}\label{obs:CW:empty}
If $\gaap C \in \cC$ is contained in $F$, then $\gap C\pig[ \phi(W) \pig] = \emptyset$. 
\end{observation}

\begin{proof}
Suppose that $C$ contained an edge $uv$ with $u,v \in \phi(W)$. Since $C \subset F$, this would imply, by~\eqref{def:F}, that $uv \in E(\phi(H))$ and $uv \not\in E(G)$. However, since $u,v \in \phi(W)$, it would then follow that
$$uv \in \phi\pig( H[W] \pig) \setminus E(G),$$
which would contradict the fact that $\phi_0\pig( H[W] \pig) \subset G$, since $\phi$ agrees with $\phi_0$ on $W$.
\end{proof}

Now, let $\cT$ denote the collection of triples $(B,C,\psi)$ such that $B \subset H$ and $C \in \cC$ have no isolated vertices and satisfy $B[W] = C\pig[ \phi(W) \pig] = \emptyset$, and $\psi \gaap\colon V(B) \to V(C)$ is a graph isomorphism from $B$ to $C$ with $\psi = \phi_0$ on $V(B) \cap W$. For each $(B,C,\psi) \in \cT$, define
\begin{equation}\label{def:events}
\cE_{(B,C,\psi)} = \big\{ \phi|_{V(B)} = \psi \big\}
\end{equation}
to be the event that $\phi$ agrees with $\psi$ on $V(B)$, and note that, by Observation~\ref{obs:CW:empty}, 
$$\cG^\cc \subset \bigcup_{(B,C,\psi) \in \cT} \cE_{(B,C,\psi)}.$$
 
It follows from these observations that we are in the setting of Lemma~\ref{LSzLL}, and that to show that $\cG$ holds with positive probability, it will suffice to show that the inequality~\eqref{eq:LSz:condition} holds for each triple $(B,C,\psi)$ in our family. Let us write $\tv(B)$ for the number of \emph{non-root} vertices of $B$. The next observation bounds the probability of the event $\cE_{(B,C,\psi)}$.  
 
\begin{observation}\label{obs:event:probability}
$$\Pr\pig( \cE_{(B,C,\psi)} \pig) \le \bigg( \frac{6}{n} \bigg)^{\tv(B)}$$
for every $(B,C,\psi) \in \cT$. 
\end{observation}

\begin{proof} 
Since $\phi$ induces a random bijection between the non-root vertices of $H$ and $G$, and recalling that $|W| \le n/2$, we have 
$$\Pr\pig( \cE_{(B,C,\psi)} \pig) \le \frac{1}{(n-|W|)_{\tv(B)}} \le \bigg( \frac{2e}{n} \bigg)^{\tv(B)} \le \bigg( \frac{6}{n} \bigg)^{\tv(B)},$$
as claimed. 
\end{proof}

We will say that two events $\cE_1 = \cE_{(B_1,C_1,\psi_1)}$ and $\cE_2 = \cE_{(B_2,C_2,\psi_2)}$ \emph{conflict}, and write $\cE_1 \sim \cE_2$, if either $B_1$ and $B_2$ contain a common non-root vertex, or $C_1$ and $C_2$ contain a common non-root vertex. Observe that this is exactly the   definition~\eqref{conflict2}. Moreover, define 
$$\cT^* = \big\{ \cE_{(B,C,\psi)} : (B,C,\psi) \in \cT \big\},$$
and given a non-root vertex $z$ of either $H$ or $G$ and an event $\cE = \cE_{(B,C,\psi)} \in \cT^*$, let us write
$$z \in \cE \qquad \Longleftrightarrow \qquad z \in B \quad \text{or} \quad z \in C.$$ 
Let $\alpha = 2^{-8}$. We will prove the following bound on the number of events in our family with a given number of non-root vertices that contain a given vertex $z$. 

\begin{lemma}\label{lem:vaim}
For each vertex $z$, there are at most $(\alpha n)^k$ events $z \in \cE \in \cT^*$ with $\tv(B) = k$.
\end{lemma}

Before proceeding to the proof of Lemma~\ref{lem:vaim}, which is somewhat lengthy, let us first show that it implies Lemma~\ref{lem:extending:phi}. 

\begin{proof}[Proof of Lemma~\ref{lem:extending:phi}, assuming Lemma~\ref{lem:vaim}]
For each event $\cE = \cE_{(B,C,\psi)}$ in our family, set
\begin{equation}\label{def:xE}
x_{\cE} = 2^{\tv(B)} \Pr(\cE),
\end{equation}
and note that $0 \le x_{\cE} < 1/2$, by Observation~\ref{obs:event:probability}. By Lemma~\ref{LSzLL} and the observations above, it will suffice to show that
\begin{equation}\label{eq:LSz:forEs}
\Pr(\cE) \le x_{\cE} \prod_{\cE' \sim \gap\cE} \pig( 1 - x_{\cE'} \pig)
\end{equation}
for each event $\cE$ in our family. 

To prove~\eqref{eq:LSz:forEs}, observe first that for any $\cE$, we have $\cE' \sim \cE$ if and only if there is some vertex $z$ in both $\cE$ and $\cE'$. By Observation~\ref{obs:event:probability} and Lemma~\ref{lem:vaim}, it follows that 
$$\sum_{\cE' \sim \gap\cE} x_{\cE'} \le \sum_{z \inaa \cE} \gaap \sum_{\cE' \ni \gap z} x_{\cE'} \le \sum_{z \inaa \cE} \sum_{k \eqa 1}^n (\alpha n)^k \bigg( \frac{12}{n} \bigg)^k \le \sum_{z \inaa \cE} 2^{-3} = \frac{\tv(B)}{4}$$
for every event $\cE$, since $B$ and $C$ both have $\tv(B)$ non-root vertices, and $\alpha = 2^{-8}$. 

Since $x_{\cE'} \le 1/2$, it follows that
$$\prod_{\cE' \sim \gap\cE} \pig( 1 - x_{\cE'} \pig) \ge \exp\bigg( - 2 \sum_{\cE' \sim \gap\cE} x_{\cE'} \bigg) \ge e^{-\tv(B)/2} \ge 2^{-\tv(B)},$$
and hence~\eqref{eq:LSz:forEs} holds, as claimed. Lemma~\ref{LSzLL} now implies that $\Pr(\cG) > 0$, as required.
\end{proof}

\subsection{The proof of Lemma~\ref{lem:vaim}}

It remains to prove Lemma~\ref{lem:vaim}, which unfortunately requires some slightly repetitive case analysis. To keep the tedious checking to a minimum, we will first make a few general observations that will be useful in the counting. Let us fix the vertex $z$ throughout this subsection, and count events $\cE = \cE_{(B,C,\psi)}$ with $z \in \cE$. 

The two main divisions in the case analysis will depend on whether $z$ is in $H$ or $G$, and whether or not the component containing $z$ contains a root vertex. However, we will also need to deal separately with the case in which some component of $B$ intersects two different parts of the partition of $W$. We will therefore say that a component of $B$ is:\vskip0.1cm
\begin{itemize}
\item \emph{bridging} if it intersects at least two of the sets $W_1,\ldots,W_\ell$.\vskip0.08cm
\item \emph{rooted} if it intersects exactly one of the sets $W_1,\ldots,W_\ell$.\vskip0.08cm
\item \emph{unrooted} otherwise (that is, if it is disjoint from $W$).\vskip0.1cm
\end{itemize}
Define $u(B)$ to be the number of unrooted components of $B$, and $b(B)$ to be the number of bridging components. Recall also that we write $\tv(B)$ for the number of non-root vertices of $B$, and let $e(B)$ be the number of edges of $B$. 

Recall that we write $\omega = n^{\eps}$, partly for less cluttered notation, and partly to emphasize that for much of the proof, all we need about $\omega$ is that it tends to infinity. The following inequality follows from~\eqref{eq:pq} and the properties of the partition of $W = W_1 \cup \cdots \cup W_\ell$. 

\begin{lemma}\label{lem:nvqe}
$$n^{\tv(B)} q^{e(B)} \ge \omega^{e(B)} m^{u(B)} n^{4b(B)}$$
for every graph $B \subset H$ with no isolated vertices and $B[W] = \emptyset$. 
\end{lemma}

\begin{proof}
Let $B_1,\ldots,B_r$ be the components of $B$, and observe that
\begin{equation}\label{obs:components}
n^{\tv(B)} q^{e(B)} = \prod_{i \eqa 1}^r n^{\tv(B_i)} q^{e(B_i)},
\end{equation}
where $\tv(B_i)$ is the number of non-root vertices of $B_i$. We will bound each term on the right-hand side in a different way, depending on whether $B_i$ is bridging, rooted or unrooted. 

Note first that if $B_i$ is an unrooted component, then by~\eqref{eq:pq} and since $p = \omega^6 q$, we have
\begin{equation}\label{nvu}
 n^{\tv(B_i)} q^{e(B_i)} \ge \omega^{2e(B_i)} m.
\end{equation}
Next, observe that each rooted component $B_i$ can be viewed as an extension in $H$ of one of the sets $W_j$. Since all such extensions are easy, by~\eqref{def:extgood} and since $p = \omega^6 q$, we have
\begin{equation}\label{nvr}
 n^{\tv(B_i)} q^{e(B_i)} \ge \omega^{e(B_i)}.
\end{equation}
Finally, if $B_i$ is a bridging component that intersects exactly $s \ge 2$ different sets $W_j$, then we claim that 
$$|V(B_i) \cap W| \le Ks \qquad \text{and} \qquad e(B_i) \ge \frac{Ds}{2} = \frac{2Ks}{\eps}.$$
The upper bound on the number of root vertices of $B_i$ holds because each set $W_j$ has size at most $K$. To prove the lower bound on $e(B_i)$, recall that $d_H(W_i,W_j) \ge D$ for every $1 \le i < j \le \ell$, and therefore $B_i$ contains at least $D/2$ edges within distance $D/2$ of $W_j$, for each $W_j$ intersecting $B_i$, and these sets of edges are all disjoint. By~\eqref{eq:pq}, it follows that
\begin{equation}\label{nvspanning}
n^{\tv(B_i)} q^{e(B_i)} \ge \omega^{2e(B_i)} m \cdot n^{-Ks} \ge \omega^{e(B_i)} n^4,
\end{equation}
where the first step holds because $\tv(B_i) \ge v(B_i) - Ks$ and $p = \omega^6 q$, and the second because $m \ge n$ and $\omega = n^\eps$, and therefore $\omega^{e(B_i)} \ge \omega^{2Ks/\eps} \ge n^{Ks+3}$.

Combining~\eqref{obs:components},~\eqref{nvu},~\eqref{nvr} and~\eqref{nvspanning} proves the claimed bound.
\end{proof}

We will next bound the number of choices for the pair $(B,\psi)$, given $C$. 

\begin{lemma}\label{lem:B:given:C}
Given $\gap C \in \cC$ with $\gap e(C) = t$ and $\gap u(C) = u$, there are at most 
$$O(1)^t n^u$$ 
pairs $(B,\psi)$ such that $(B,C,\psi) \in \cT$. 
\end{lemma}

\begin{proof}
Note that choosing $B$ and $\psi$ is exactly the same as choosing an embedding (injective graph homomorphism) $\theta$ from $C$ to $H$ where the images of the root vertices are already fixed. We count such embeddings by choosing the images $\theta(u)$ of vertices $u\in V(C)$ one-by-one, taking $u$ to be a neighbour in $C$ of some $v$ such that $\theta(v)$ has already been chosen, except when we start a new unrooted component. Since $\Delta(H) \le \Delta$, there are at most $n$ choices for $\theta(u)$ each time we start a new component, and at most $\Delta$ otherwise, and hence at most 
$$\Delta^{\tv(B)} n^{u(B)} = O(1)^{e(B)} n^{u(B)}$$ 
choices for the pair $(B,\psi)$, as claimed.
\end{proof}

We can now easily bound the number of events with at least one bridging component.  

\begin{lemma}\label{lem:spanning} 
There are at most $(\alpha n)^{k-1}$ triples $(B,C,\psi) \in \cT$ with $\tv(B) = k$ and $b(B) \ge 1$. 
\end{lemma}

\begin{proof}
We will bound the number of triples with $e(B) = t$ and $u(B) = u$, and then sum over $t$ and $u$. Recall that $w_q(\cC) \le m \le n^2$, and observe that therefore
$$\big| \big\{ C \in \cC : e(C) = t \big\} \big| \le q^{-t} w_q(\cC) \le q^{-t} n^2.$$ 
Moreover, by Lemma~\ref{lem:B:given:C}, there are at most $O(1)^t n^u$ choices for the pair $(B,\psi)$, given $C$. Recalling from Lemma~\ref{lem:nvqe} that
$$n^{\tv(B)} q^{e(B)} \ge \omega^{e(B)} m^{u(B)} n^{4b(B)},$$ 
it follows that the number of events with $\tv(B) = k$, $e(B) = t$, $u(B) = u$ and $b(B) = b \ge 1$ is at most
$$\bigg( \frac{O(1)}{q} \bigg)^t n^{u+2} \le \bigg( \frac{O(1)}{\omega} \bigg)^t \bigg( \frac{n}{m} \bigg)^u n^{k + 2 - 4b} \le \bigg( \frac{O(1)}{\omega} \bigg)^t n^{k - 2},$$
since $m \ge n$. Since $\omega \gg 1$, the lemma follows by summing over $t$ and $u$ with $t \ge u$.
\end{proof}

Bounding the number of triples with $z$ in an unrooted component is similar. We will again count triples with $e(B) = t$ and $u(B) = u$, and then sum over $t$ and $u$.

\begin{lemma}\label{lem:unrooted} 
There are at most $o(1)^k n^k$ triples $(B,C,\psi) \in \cT$ with $\tv(B) = k$ such that $z$ is contained in an unrooted component.
\end{lemma}

\begin{proof}
Suppose first that $z \in V(G)$, and observe that $z \notin X$, since $X \subset \phi(W)$ and $z$ is not a root. It follows that $w_{q/2}(\cC_z) \le m/n$, by~\eqref{def:X}, and therefore
$$\big| \big\{ C \in \cC_z : e(C) = t \big\} \big| \le \bigg( \frac{2}{q} \bigg)^t w_{q/2}\pig( \cC_z \pig) \le \bigg( \frac{2}{q} \bigg)^t \frac{m}{n}.$$  
Moreover, by Lemma~\ref{lem:B:given:C} there are $O(1)^t n^u$ choices for the pair $(B,\psi)$, given $C$, $t$ and $u$. 

On the other hand, if $z \in V(H)$, then we begin by choosing $\psi(z)$, for which there are at most $n$ choices. Since $X \subset \phi(W)$ and $\psi(z)$ is a non-root vertex, we have $\psi(z) \notin X$, and it follows that $w_{q/2}(\cC_{\psi(z)}) \le m/n$, by~\eqref{def:X}, and therefore
$$\big| \big\{ C \in \cC_{\psi(z)} : e(C) = t \big\} \big| \le \bigg( \frac{2}{q} \bigg)^t w_{q/2}\pig( \cC_{\psi(z)} \pig) \le \bigg( \frac{2}{q} \bigg)^t \frac{m}{n}.$$  
Moreover, since we have already fixed the image of $z$, the proof of Lemma~\ref{lem:B:given:C} implies that there are at most $O(1)^t n^{u-1}$ choices for the pair $(B,\psi)$, given $\psi(z)$, $C$, $t$ and $u$.

In either case, it follows that the number of triples with $\tv(B) = k$, $e(B) = t$ and $u(B) = u$ is at most
$$O(1)^t q^{-t} n^{u - 1} m .$$
Recalling from Lemma~\ref{lem:nvqe} that
$$n^{\tv(B)} q^{e(B)} \ge \omega^{e(B)} m^{u(B)},$$
it follows that the number of triples with $\tv(B) = k$, $e(B) = t$ and $u(B) = u$ is at most
\begin{equation}\label{eq:unrooted:last:step}
\bigg( \frac{O(1)}{\omega} \bigg)^t n^{k} \bigg( \frac{n}{m} \bigg)^{u - 1} \le \bigg( \frac{O(1)}{\omega} \bigg)^t n^{k}.
\end{equation}
since $m \ge n$ and $u(B) \ge 1$ (since the component containing $z$ is unrooted). Summing over $t$ and $u$ with $u \le k$ and $t\ge k/2$, and recalling that $\omega \gg 1$, the claimed bound follows. 
\end{proof}

It remains to bound the number of triples with $z$ in a rooted component. Here the counting will be slightly more complicated, and we will need to deal with the cases $z \in V(H)$ and $z \in V(G)$ separately. We begin with the case $z \in V(H)$, where we will use our assumptions that $\phi$ envelops $X$ and avoids $Y$. 

\begin{lemma}\label{lem:rooted:H}
If $z \in V(H)$, then there are at most $o(1)^k n^k$ triples $(B,C,\psi) \in \cT$ with $\tv(B) = k$ and $b(B) = 0$ such that $z$ is contained in a rooted component.
\end{lemma}

\begin{proof}
We will count the triples with $e(B) = t$ and $e(B_1) = s$, where $B_1$ is the component of $B$ containing $z$. Note that there are $O(1)^{s}$ choices for $B_1$, given $z$, since it is a subgraph of $H$, which has maximum degree at most $\Delta$. We now split into two cases. 

\medskip
\noindent Case 1: $B_1$ has at least two roots. 
\medskip

Let $v,w \in V(B_1) \cap W$, and note that, since $b(B) = 0$, we have $v,w \in W_i$ for some $i \in [\ell]$. It follows that $v,w \in \del W_i$, since they are vertices of $B$, and therefore must each have a non-root neighbour. Recalling Definition~\ref{def:envelops:and:avoids}, it follows that $\{\phi(v),\phi(w)\} \notin Y$, since $\phi$ avoids $Y$, and hence $w_{q/2}\pig( \cC_{v,w} \pig) \le 1$, by~\eqref{def:Y}. We therefore have 
$$\big| \big\{ C \in \cC_{v,w} : e(C) = t \big\} \big| \le \bigg( \frac{2}{q} \bigg)^t w_{q/2}(\cC_{v,w}) \le \bigg( \frac{2}{q} \bigg)^t.$$  
Moreover, by Lemma~\ref{lem:B:given:C} there are at most $O(1)^t n^u$ choices for the pair $(B,\psi)$, given $C$.


Recalling from Lemma~\ref{lem:nvqe} that
$$n^{\tv(B)} q^{e(B)} \ge \omega^{e(B)} m^{u(B)},$$
it follows that the number of events with $\tv(B) = k$, $e(B) = t$ and $u(B) = u$ is at most
$$O(1)^t q^{-t} n^u \le \bigg( \frac{O(1)}{\omega} \bigg)^t n^{k} \bigg( \frac{n}{m} \bigg)^u \le \bigg( \frac{O(1)}{\omega} \bigg)^t n^{k},$$
since $m \ge n$, so summing over $t$, $u$ and $s$ with $t \ge \max\{ u, s, k/2 \}$ gives the claimed bound.

\pagebreak
\noindent Case 2: $B_1$ has only one root. 
\medskip

Choosing $B_1$ determines the root $v$ and its image $\phi_0(v) = w \in C$. Crucially, note that $w \not\in X$, since $v \in \del W$ and $X \subset \phi\pig( W_\bullet \pig)$. By~\eqref{def:X}, it follows that $w_{q/2}\pig( \cC_w \pig) \le m / n$, and hence
$$\big| \big\{ C \in \cC_w : e(C) = t \big\} \big| \le \bigg( \frac{2}{q} \bigg)^t w_{q/2}\pig( \cC_w \pig) \le \bigg( \frac{2}{q} \bigg)^t \frac{m}{n}.$$  
Moreover, by Lemma~\ref{lem:B:given:C} there are at most $O(1)^t n^u$ choices for the pair $(B,\psi)$, given $C$.

In this case we can't simply apply Lemma~\ref{lem:nvqe}. Instead, for $B_1$ we note that~\eqref{eq:pq} implies
$$n^{\tv(B_1)+1} q^{e(B_1)} \ge \omega^{e(B_1)} m,$$
since $B_1 \subset H$ has $\tv(B_1) + 1$ vertices and $e(B_1)$ edges, and $p = \omega^6 q$. Applying Lemma~\ref{lem:nvqe} to the graph $B - B_1$, it follows that
$$n^{\tv(B)+1} q^{e(B)} \ge \omega^{e(B)} m^{u(B) + 1}.$$
The number of triples with $\tv(B) = k$, $e(B) = t$ and $u(B) = u$ is therefore at most
$$O(1)^t q^{-t} n^{u-1} m \le \bigg( \frac{O(1)}{\omega} \bigg)^t n^k \bigg( \frac{n}{m} \bigg)^u \le \bigg( \frac{O(1)}{\omega} \bigg)^t n^{k},$$
since $m \ge n$, so we can again sum over $t$, $u$ and $s$ with $t \ge \max\{ u, s, k/2 \}$. 
\end{proof}

When $z \in V(G)$ the proof is different; in particular, it uses the fact that $\delta = o(1)$. 

\begin{lemma}\label{lem:rooted:C}
If $z \in V(G)$, then there are at most $o(1)^k n^k$ triples $(B,C,\psi) \in \cT$ with $\tv(B) = k$ and $b(B) = 0$ such that $z$ is contained in a rooted component.
\end{lemma}

In the proof we will need the following consequence of the minimality of $w_q(\cC)$. 

\begin{observation}\label{obs1}
For any non-empty set $E$ of edges outside $G$, and any $a \ge 1$, there are at most $q^{-a}$ sets $C \in \cC$ with $E \subset C$ and $|C| = |E| + a$. 
\end{observation}

\begin{proof}
This follows by the minimality of $\cC$. Indeed, if there were more than $q^{-a}$ such sets  then we could replace them by the single set $E$ and obtain a cover with smaller $w_q$.
\end{proof}

\begin{proof}[Proof of Lemma~\ref{lem:rooted:C}]
We divide into two cases, according to $e(B)$. 

\medskip
\noindent Case 1: $e(B) \le 4/\eps$. 
\medskip

We will count triples with $e(B) = t$, $u(B) = u$ and $e(B_1) = s$, where $B_1$ is again the component of $B$ containing $z$. To choose $B_1$, we first choose which vertex of $H$ maps to $z$, for which there are $O(|W|)$ choices since it must be within distance $s\le t \le 4/\eps$ of the boundary of $W$. Then there are $O(1)^{s}$ choices for $B_1$ (which is $O(1)$, since $s$ is bounded), and very crudely at most $n^{\tv(B_1) - 1}$ choices for $C_1$ (the component of $C$ corresponding to $B_1$), since the root vertices were already fixed, as was one non-root vertex, namely $z$. 

Now, by Observation~\ref{obs1} there are at most $q^{s - t}$ choices for the remaining components of~$C$, and by Lemma~\ref{lem:B:given:C} there are at most $O(1)^t n^u = O(n^u)$ choices for the rest of $B$ and for~$\psi$. The total number of choices is thus
$$O\big( \gap |W| \gaaap q^{s - t} \gap n^{u + \tv(B_1)-1} \big).$$
Now, applying Lemma~\ref{lem:nvqe} to $B - B_1$, we have 
$$n^{\tv(B) - \tv(B_1)} q^{e(B) - e(B_1)} \ge \omega^{e(B) - e(B_1)} m^{u(B)},$$
since $B_1$ is rooted, and hence the number of events with $\tv(B) = k$, $e(B) = t$, $e(B_1) = s$ and $u(B) = u$, and $z$ in a rooted component of $C$, is at most
$$O(|W|) \cdot n^{k - 1} \bigg( \frac{n}{m} \bigg)^u = O\pig( \delta n^k \pig) = o(n^k),$$
since $m \ge n$ and $|W| \le \delta n = o(n)$. Since $k \le 2t = O(1)$, this implies the claimed bound. 

\medskip
\noindent Case 2: $e(B) > 4/\eps$. 
\medskip

In this case we count in the more usual way, starting with $C$, and use the fact that $\omega = n^\eps$. To be precise, note that $z \notin X$, and therefore $w_{q/2}\pig( \cC_z \pig) \le m / n$, by~\eqref{def:X}, and thus
$$\big| \big\{ C \in \cC_z : e(C) = t \big\} \big| \le \bigg( \frac{2}{q} \bigg)^t w_{q/2}\pig( \cC_z \pig) \le \bigg( \frac{2}{q} \bigg)^t \frac{m}{n}.$$  
By Lemma~\ref{lem:B:given:C} there are at most $O(1)^t n^u$ choices for the pair $(B,\psi)$, given $C$, and by Lemma~\ref{lem:nvqe} we have
$$n^{\tv(B)} q^{e(B)} \ge \omega^{e(B)} m^{u(B)}.$$
The number of events with $\tv(B) = k$, $e(B) = t > 4/\eps$, $e(B_1) = s$ and $u(B) = u$, and $z$ in a rooted component of $C$, is therefore at most
$$O(1)^t q^{-t} n^{u-1} m \gap \le \bigg( \frac{O(1)}{\omega} \bigg)^t \gap n^k \bigg( \frac{n}{m} \bigg)^{u-1} \hspace{-0.05cm} \le \bigg( \frac{O(1)}{\omega} \bigg)^t \gap \frac{m}{n} \cdot n^{k},$$
since $m \ge n$. Summing over $t > \max\{ 4/\eps, k/2 \}$ and $s$ and $u$ with $\max\{ s, u \} \le t$, and noting that $\omega^{t/2} \ge \omega^{2/\eps} = n^2 \ge m/n$, this is at most $o(1)^k n^k$, as required.
\end{proof}

Combining the last few lemmas, we obtain Lemma~\ref{lem:vaim}. 

\begin{proof}[Proof of Lemma~\ref{lem:vaim}]
By Lemmas~\ref{lem:spanning},~\ref{lem:unrooted},~\ref{lem:rooted:H} and~\ref{lem:rooted:C}, there are at most $(\alpha n)^k$ triples $(B,C,\psi) \in \cT$ with $\tv(B) = k$ and $z \in \cE_{(B,C,\psi)}$, since each such triple satisfies either $b(B) \ge 1$, or $z$ is in an unrooted component, or $b(B) = 0$ and $z$ is in a rooted component. 
\end{proof}

We showed earlier that this implies Lemma~\ref{lem:extending:phi}, which in turn implies Lemma~\ref{cover:again}. 

\begin{proof}[Proof of Lemma~\ref{cover:again}]
By Lemma~\ref{lem:extending:phi}, there exists a bijection $\phi \colon V(H) \to V(G)$ such that
$$F = E(\phi(H)) \setminus E(G) \in \cF_H(G)$$
does not contain any element $C \in \cC$, and hence $\cC$ is not a cover of $\cF_H(G)$. This contradicts our assumption that there exists a cover $\cC$ of $\cF_H(G)$ with $w_q(\cC) < \delta m$, as required.
\end{proof}

\begin{remark}\label{remark:cover}
In the proof of Lemma~\ref{cover} we used the bound $\omega \ge n^\eps$ twice, in the proof of Lemma~\ref{lem:nvqe} (when bounding the contribution of bridging components) and in the proof of Lemma~\ref{lem:rooted:C}, to deal with the case in which $B$ has a single large rooted component. 
\end{remark}

\section{Concluding remarks} \label{sec:conc}

Our main theorem gives an upper bound on the threshold for universality with respect to a family $\cH$ of bounded-degree graphs, in terms of the maximum $2$-density of a member $H\in \cH$. We believe that the natural dependence for this threshold should instead be in terms of the \emph{$1$-density} of a graph $H$,
$$m_1(H) = \max \bigg\{ \gaaap \frac{e(F)}{v(F)-1} \gaap : \gaap F \subset H, \, v(F) \ge 2 \gap \bigg\}.$$
Observe that $m_2(H) \ge m_1(H) \ge 1$ for every graph $H$ with $\Delta(H) \ge 2$. 
We conjecture that the following strengthening of Theorem~\ref{thm:universality:m2H} is true.

\begin{conjecture}\label{conj:1dens}
Let $\gaap \Delta \ge 2$, $\lambda \ge 1$ and $\gaap \eps > 0$ be fixed. If $\gaap p \ge n^{-1/\lambda + \eps}$ then with high probability $G(n,p)$ contains every graph $H$ with $n$ vertices, $\Delta(H) \le \Delta$ and $m_1(H) \le \lambda$. 
\end{conjecture}

Note that if $H$ contains $\Omega(n)$ copies of a graph $F$ with $m_1(H) = e(F)/(v(F)-1)$ and $p \ll n^{-1/m_1(H)}$, then, writing $X_F$ for the number of copies of $F$ in $G(n,p)$, we have 
$$\Pr\big( H \subset G(n,p) \big) = O\bigg( \frac{\Ex[ X_F ]}{n} \bigg) = O\big( n^{v(F) - 1} p^{e(F)} \big) = o(1).$$ 
Thus, the exponent in the conjecture would be best possible for families containing such $H$. In particular, a proof of Conjecture~\ref{conj:1dens} would determine the threshold for universality of graphs with maximum degree at most $\Delta$ up to a factor of $n^{o(1)}$, since
$$m_1(H) \le m_1\pig( K_{\Delta+1} \pig) = \frac{\Delta + 1}{2}$$ 
for every graph $H$ with $\Delta(H) \le \Delta$.

\subsection{Reducing Conjecture~\ref{conj:1dens} to the Campos--Samotij--Cheng conjecture}\label{sec:CSC} 

The main remaining obstacle to proving Conjecture~\ref{conj:1dens} is the factor of $\delta$ in the bound on $p$ in the statement of Theorem~\ref{thm:CC}. Campos and Samotij~\cite[Question~7.1]{CS} asked, and Campos and Cheng~\cite[Conjecture~1.3]{CC} conjectured, that the dependence on $\delta$ can be removed.

\begin{conjecture}[Campos and Cheng]\label{CSC:conj}
There exists an absolute constant $C$ such that the following holds. Let $N \in \N$, $0 < q < \delta < 1/2$ and 
\begin{equation}\label{CCcond}
 p \ge C q \log N.
\end{equation}
If $\gaap \cF$ is an $N$-vertex hypergraph such that $w_q(\cC) \ge 4\delta qN$ for every cover $\cC$ of $\cF$, then 
$$\Pr\big( e\pig( \cF[V_p] \pig) = 0 \big) \le e^{-\delta pN}.$$
\end{conjecture}

Replacing the application of Theorem~\ref{thm:CC} in the proof of Theorem~\ref{thm:universality:m2H} with Conjecture~\ref{CSC:conj} would imply Conjecture~\ref{conj:1dens}.

\begin{theorem}\label{conj:implies:conj}
Conjecture~\ref{CSC:conj} implies Conjecture~\ref{conj:1dens}.
\end{theorem}

To prove this theorem we simply repeat the proof of Theorem~\ref{thm:universality:m2H} with $m = n$; for completeness, we give the details.

\begin{proof}[Proof of Theorem~\ref{conj:implies:conj}]
Fix $\Delta \ge 2$ and $\lambda \ge 1$, and let $p \ge \omega^8 n^{-1/\lambda}$ and $m = n$. The first step is to show that every graph $H$ with $n$ vertices, $\Delta(H) \le \Delta$ and $m_1(H) \le \lambda$ is contained in the family $\cH$. Indeed, by the definition of $m_1(H)$, if $p_0 = n^{-1/\lambda}$ then 
$$n^{v(F)} p_0^{e(F)} \ge n$$
for every subgraph $F \subset H$ with $e(F) \ge 1$, and therefore 
$$n^{v(F)} p^{e(F)} \ge \omega^{8e(F)} m$$
as claimed. It will therefore suffice to prove that the random graph $G(n,2p)$ is universal for the family $\cH$ with high probability. 

To show this, note first that, by Lemmas~\ref{preembed} and~\ref{cover}, if $G_1 \sim G(n,p)$, $\delta = \omega^{-1}$ and $\delta' = \omega / pn$, then with high probability 
$$w_q(\cC) \ge \delta m \ge 4\delta' qN$$
for every cover $\gap \cC$ of $\cF_H(G_1)$, where $q = \omega^{-6} p$ and $N = {n \choose 2}$. Since
$$p = \omega^6 q \gg q \log N,$$
it follows by Conjecture~\ref{CSC:conj} that if $G_2 \sim G(n,p)$, then
$$\Pr\big( H \not\subset G_1 \cup G_2 \big) \le e^{-\delta' pN},$$
since if $G_1 \cup G_2$ is $H$-free, then $G_2$ is an independent set in $\cF_H(G_1)$. 

Finally, since $\delta' p N = \Omega(n^{1+\eps})$, and recalling that there are at most $n^{O(n)}$ graphs in $\cH$, the theorem follows by taking a union bound over $H \in \cH$.
\end{proof}

Note that we didn't actually need the full strength of Conjecture~\ref{CSC:conj} in the proof above: a sub-polynomial dependence of $C$ on $\delta$ would have sufficed, and we could also afford an additional multiplicative error of the form $n^{o(1)}$.

\subsection{A few more applications of Theorem \ref{thm:universality:m2H}}\label{sec:applications}

In this subsection we will note a few other applications of our main theorem, which may be of interest to some readers. Each follows from Theorem \ref{thm:universality:m2H} simply by bounding the $2$-density of each member of the family. The first gives a sharp bound for graphs with maximum degree $\Delta$ and large girth.  

\begin{corollary}\label{cor:girth}
For each $\gap \Delta \ge 2$ and $\gap \eps > 0$, there exists $k$ such that the following holds. If $\gaap p \ge n^{-2/\Delta + \eps}$, then with high probability $G(n,p)$ contains every graph $H$ with $n$ vertices, $\Delta(H) \le \Delta$ and girth at least $k$. 
\end{corollary}

\begin{proof} 
By Theorem~\ref{thm:universality:m2H}, it suffices to show that for $\eps>0$ and $\Delta\ge 2$ fixed, if $k$ is large enough then every graph $H$ with $\Delta(H)\le\Delta$ and girth at least $k$ has $m_2(H)\le \tfrac{\Delta}{2} + \eps$. Let $F$ be a subgraph of such an $H$ with $v(F)\ge 3$. Then either $F$ is a forest, in which case
$$\frac{e(F)-1}{v(F)-2} \le 1,$$
or $F$ contains a cycle, in which case $v(F)\ge k$ and so
$$\frac{e(F)-1}{v(F)-2} \gap \le \gap \frac{e(F)}{v(F)} \cdot \frac{k}{k-2} \gap \le \gap \frac{\Delta}{2} \cdot \frac{k}{k-2} \gap \le \gap \frac{\Delta}{2}+\eps,$$
for $k = k(\eps,\Delta)$ large enough.
\end{proof}

To see that the bound on $p$ in Corollary~\ref{cor:girth} is sharp up to a factor of $n^{o(1)}$, recall that there exist $\Delta$-regular graphs with no short cycles, and note that a $\Delta$-regular graph  has expectation threshold at most $n^{-2/\Delta}$. The next corollary gives a tight bound for planar graphs. 

\begin{corollary} \label{cor:planar}
Let $\gap \Delta$ and $\gap \eps > 0$ be fixed. If $\gaap p \ge n^{-1/3 + \eps}$, then with high probability $G(n,p)$ contains every planar graph $H$ with $n$ vertices and $\Delta(H) \le \Delta$. 
\end{corollary}

\begin{proof}
Since $e(F) \le 3v(F) - 6$ for any planar graph $F$ with $v(F)\ge 3$, we have 
$$\frac{e(F) - 1}{v(F) - 2} \le \frac{3v(F) - 7}{v(F) - 2} < 3$$
for every subgraph of a planar graph $H$. It follows that $m_2(H) < 3$, and therefore the corollary follows from Theorem \ref{thm:universality:m2H}. 
\end{proof}

To see that the bound on $p$ in Corollary~\ref{cor:planar} is sharp, recall that there exist planar graphs with $n$ vertices and $3n - 6$ edges. We are not aware of any previous work on universality for bounded-degree planar graphs in random graphs, though there has been significant interest in the existence of sparse universal graphs for the family of planar graphs~\cite{Capalbo,EJM}.

Our final corollary concerns bipartite graphs. 

\begin{corollary} \label{cor:bipartite}
Let $\gap \Delta \ge 2$ and $\gap \eps > 0$ be fixed. If $\gaap p \ge n^{-2/(\Delta+1) + \eps}$, then with high probability $G(n,p)$ contains every bipartite graph $H$ with $n$ vertices and $\Delta(H) \le \Delta$. 
\end{corollary}

\begin{proof}
Note first that if $3 \le v(F) \le 2\Delta$ and $F$ is bipartite, then
$$\frac{e(F) - 1}{v(F) - 2} \le \frac{v(F)^2/4 - 1}{v(F) - 2} \le \frac{\Delta^2 - 1}{2\Delta - 2} = \frac{\Delta + 1}{2}.$$
Now observe that if $\Delta(H) \le \Delta$, then $e(F) \le \pig( \Delta / 2 \pig) \gap v(F)$ for every subgraph $F \subset H$, and if $v(F) \ge 2\Delta$ it follows that
$$\frac{e(F) - 1}{v(F) - 2} \le \frac{\Delta v(F) - 2}{2 v(F) - 4} \le \frac{2\Delta^2 - 2}{4\Delta - 4} = \frac{\Delta + 1}{2}.$$
Combining these two inequalities, it follows that $m_2(H) \le (\Delta + 1) / 2$ for every bipartite graph with maximum degree $\Delta$, so the claim follows from Theorem~\ref{thm:universality:m2H}.
\end{proof}

This is the best-known bound for universality of bounded-degree bipartite graphs, but we do not expect it to be sharp. Indeed, it would follow from Conjecture~\ref{conj:1dens} that the correct exponent is $(2\Delta-1)/\Delta^2$, matching the threshold of a $K_{\Delta,\Delta}$-factor.

\subsection{Almost-spanning universality} \label{sec:almost}

In this final subsection, we note that the proof of our main theorems become significantly simpler if we restrict to almost-spanning graphs, and we moreover obtain a polylogarithmic error, instead of an error of the form $n^{o(1)}$. The proof of the following theorem is much easier than that of Theorem~\ref{thm:universality:m2H}.

\begin{theorem}\label{thm:m2H:almost}
Let $\gap \Delta \ge \lambda \ge 1$ and $\gap \eps > 0$ be fixed. If $\gaap p \gg n^{-1/\lambda} \gap ( \log n )^2$, then with high probability $G(n,p)$ contains every $H$ with $(1 - \eps)n$ vertices, $\Delta(H) \le \Delta$ and $m_2(H) \le \lambda$. 
\end{theorem}

In this case there is no need for the pre-embedding phase (Lemma~\ref{preembed}), since when applying the local lemma in the proof of Lemma~\ref{cover} we can simply avoid using the bad vertices $X$ as vertices of $H$. This also bypasses many of the technicalities in the proof of Lemma~\ref{cover} because we no longer need to worry about bridging or rooted components. 

To be precise, let $\omega \to \infty$ and $\delta \to 0$ arbitrarily slowly, set
\begin{equation}\label{eq:q}
q = \omega^2 n^{-1/\lambda} 
\end{equation}
and $m = qn^2$, and observe that if $m_2(H) \le \lambda$, then
\begin{equation}\label{eq:almost:cH}
n^{v(F)} q^{e(F)} \ge \omega^{e(F)} m
\end{equation}
for every subgraph $F \subset H$ with $e(F) \ge 1$. We will sketch the proof of the following lemma, which replaces Lemma~\ref{cover} in the almost-spanning setting. 

\begin{lemma}\label{cover:almost}
If $H$ is a graph with $v(H) \le (1 - \eps)n$, $\Delta(H) \le \Delta$ and $m_2(H) \le \lambda$, then
$$w_q(\cC) \ge \delta m$$
for every cover $\gap \cC$ of $\cF_H$, the hypergraph encoding copies of $H$ in $E(K_n)$.
\end{lemma}

\begin{proof}
Let $\cC$ be a cover of $\cF_H$ that minimises $w_q(\cC)$, and suppose that $w_q(\cC) < \delta m$. Define
$$X = \big\{ v \in V(G) : w_{q/2}\pig( \cC_v \pig) \ge m/n \big\}$$
to be the set of `bad vertices' for $\cC$, as in~\eqref{def:X}, and recall that $|X| \le \delta n$, by Observation~\ref{lem:XY:small}. Let $\phi$ be a random injection of $V(H)$ into $V(G) \setminus X$, define events $\cE_{(B,C,\psi)}$ as in~\eqref{def:events}, and recall from Observation~\ref{obs:event:probability} that
$$\Pr\pig( \cE_{(B,C,\psi)} \pig) \le \bigg( \frac{6}{n} \bigg)^{v(B)}$$
for every $(B,C,\psi) \in \cT$. Now, observe that if all components are unrooted then in the proof of Lemma~\ref{lem:nvqe} we only need~\eqref{eq:almost:cH}, and that in the proof of Lemma~\ref{lem:unrooted}, we only needed $\omega \gg 1$, see ~\eqref{eq:unrooted:last:step}. Since now every component is unrooted, it follows by Lemma~\ref{lem:unrooted} that there are $o(1)^k n^k \le (\alpha n)^k$ triples $(B,C,\psi) \in \cT$ with $v(B) = k$ and $z \in \cE_{(B,C,\psi)}$, as in Lemma~\ref{lem:vaim}. 

We may therefore apply the Lu--Sz\'ekely Local Lemma, exactly as in the deduction of Lemma~\ref{lem:extending:phi} from Lemma~\ref{lem:vaim}, to show that there exists a injection $\phi \gap\colon V(H) \to V(G) \setminus X$ such that the graph $E(\phi(H)) \in \cF_H$ does not contain any element $C \in \cC$. This contradicts our assumption that there exists a cover $\cC$ of $\cF_H$ with $w_q(\cC) < \delta m$, as required.
\end{proof}

Combining Lemma~\ref{cover:almost} with Theorem~\ref{thm:CC}, we can easily show that the conclusion of Theorem~\ref{thm:universality:m2H} holds for all almost-spanning graphs in $\cH$.

\begin{proof}[Proof of Theorem~\ref{thm:m2H:almost}]
Let $H$ be a graph with $v(H) \le (1 - \eps)n$, $\Delta(H) \le \Delta$ and $m_2(H) \le \lambda$, let $q$ be as defined in~\eqref{eq:q}, and set $\delta = \omega^{-1/2}$, $m = qn^2$ and $p = \omega (\log n)^2 q$. By Lemma~\ref{cover:almost}, 
$$w_q(\cC) \ge \delta m \ge 4\delta' q N$$ 
for every cover $\gap \cC$ of $\cF_H$, where $N = {n \choose 2}$, and $\delta' = \delta / 2$, and by Theorem~\ref{thm:CC} it follows that
$$\Pr\big( H \not\subset G(n,p) \big) \le e^{-\delta' pN},$$
since $H$-free graphs are independent sets in $\cF_H$. Taking a union bound over $H \in \cH$, and recalling that $|\cH| = n^{O(n)}$, we deduce that if $p = \omega^3 \gap n^{-1/\lambda} (\log n)^2$, then with high probability $G(n,p)$ is universal for the family of almost-spanning graphs in $\cH$, as required.
\end{proof}

Note that in this case we moreover obtain a close to optimal bound on the probability that $G(n,p)$ is $H$-free for some almost-spanning graph $H \in \cH$. By dealing separately with copies of $K_4$, we also obtain a new proof of the sharp exponent for almost-spanning graphs with $\Delta(H) = 3$, which was first shown by Conlon, Ferber, Nenadov and Škorić~\cite{CFNS}. 

\begin{corollary}\label{cor:almost:maxdeg3}
Let $\gap \eps > 0$ be fixed. If $\gaap p \gg n^{-1/2} (\log n)^2$, then with high probability $\gap G(n,p)$ contains every graph $\gap H$ with $v(H) \le (1 - \eps)n$ and $\Delta(H) \le 3$. 
\end{corollary}

To deduce this from Theorem~\ref{thm:m2H:almost}, we first need to note the following bound on the $m_2$-density of a $K_4$-free graph $H$ with $\Delta(H) \le 3$.

\begin{observation}\label{obs:Delta=3}
We have $m_2(H) \le 2$ for every $\gaap K_4$-free graph $H$ with $\gaap \Delta(H) \le 3$.
\end{observation}

\begin{proof}
Simply note that if $F \subset H$ with $v(F) \ge 6$, then $e(F) \le 3v(F)/2 \le 2v(F) - 3$, and check the cases $v(F) \in \{3,4,5\}$ separately. 
\end{proof}

We can now easily deduce Corollary~\ref{cor:almost:maxdeg3} from Theorem~\ref{thm:m2H:almost}. 

\begin{proof}[Proof of Corollary~\ref{cor:almost:maxdeg3}]
Let $G=G(n,p)$. Since the expected number of $K_4$s in $G$ is much larger than $n$, a routine application of Janson's inequality shows that, with high probability, $G$ has the property that every subset of $\eps n$ vertices contains a copy of $K_4$. Moreover, by Theorem~\ref{thm:m2H:almost}, with high probability $G$ contains every graph $H$ with at most $(1 - \eps)n$ vertices, $\Delta(H) \le 3$ and $m_2(H) \le 2$. We claim that these two properties deterministically imply that $G$ contains every graph $H$ with at most $(1 - \eps)n$ vertices and maximum degree $3$. 

To prove this, let $H$ be such a graph, and partition $H$ into a $K_4$-free graph $F$ and a $K_4$-matching. Since $m_2(F) \le 2$, by Observation~\ref{obs:Delta=3}, the second property implies that $G$ contains a copy of $F$. Since $H$ has at most $(1 - \eps)n$ vertices, the first property allows us to extend this copy of $F$ to a copy of $H$, by greedily finding copies of $K_4$ in $G$. 
\end{proof}

The same argument can be repeated for larger values of $\Delta$, and gives a slight improvement over the bound in Theorem~\ref{thm:maxdeg} for almost-spanning graphs.

\begin{corollary}\label{cor:almost:maxdeg}
Fix $\gap \Delta \ge 3$, and let $\gap \eps > 0$ be sufficiently small. If $\gaap p \ge n^{-2/(\Delta+2) \gap - \gap \eps}$, then with high probability $\gap G(n,p)$ contains every almost-spanning graph $\gap H$ with $\Delta(H) \le \Delta$. 
\end{corollary}

To deduce this from Theorem~\ref{thm:m2H:almost}, simply observe that a graph $H$ with $\Delta(H) \le \Delta$ satisfies $m_2(H) = (\Delta + 2)/2$ if and only if $H$ contains a copy of $K_{\Delta+1}$, and repeat the proof of Corollary~\ref{cor:almost:maxdeg3}. The value of $\eps$ given by this proof can be improved a little further by also dealing separately with the graph obtained from $K_{\Delta+2}$ by deleting a perfect matching. 

\begin{remark}
Rajko Nenadov pointed out to us that the bound in Corollary~\ref{cor:almost:maxdeg} can in fact be improved to within a polylog-factor of the conjectured threshold, $n^{-2/(\Delta+1)}$, by combining Theorem~\ref{thm:m2H:almost} with a method introduced by Ferber, Luh and Nguyen~\cite{FLN}, and used by them to prove the same bound for the threshold of a single almost-spanning graph $H$ with maximum degree $\Delta$. The details of this proof will be made available soon. 
\end{remark}

\section*{Acknowledgements}

The work that led to this paper was carried out during several visits of PM and OR to IMPA between 2024 and 2026. The authors are grateful to IMPA for supporting these visits, and for providing us with a wonderful working environment. They would also like to thank Guillem Perarnau for introducing PM to the Lu--Sz\'ekely Local Lemma, and Simon~Griffiths and Wojciech Samotij for many edifying conversations over the years about spanning subgraphs of $G(n,p)$. We are also grateful to Rajko Nenadov for pointing out to us how the Ferber--Luh--Nguyen method can be combined with Theorem~\ref{thm:m2H:almost} to obtain a sharp bound (up to a polylogarithmic factor) for almost-spanning graphs of maximum degree $\Delta$.

\end{document}